\documentclass[11pt,reqno]{amsart}
\usepackage{amsmath,amssymb,amsthm,mathrsfs,mathtools}
\usepackage[top=1in,bottom=1in,left=1.05in,right=1.05in]{geometry}
\usepackage[expansion=false]{microtype}
\usepackage[dvipsnames]{xcolor}
\usepackage{xurl}
\usepackage[colorlinks=true,linkcolor=NavyBlue,citecolor=OliveGreen,urlcolor=NavyBlue]{hyperref}
\usepackage{enumitem,needspace}
\setlist[enumerate]{leftmargin=1.8em,topsep=3pt,itemsep=2pt}
\newtheorem{maintheorem}{Theorem}

\newtheorem{theorem}{Theorem}[section]
\newtheorem{proposition}[theorem]{Proposition}
\newtheorem{lemma}[theorem]{Lemma}
\newtheorem{corollary}[theorem]{Corollary}
\theoremstyle{definition}
\newtheorem{definition}[theorem]{Definition}
\newtheorem{example}[theorem]{Example}
\theoremstyle{remark}
\newtheorem{remark}[theorem]{Remark}
\newtheorem*{remark*}{Remark}
\numberwithin{equation}{section}
\newcommand{\Q}{\mathbb Q}
\newcommand{\Z}{\mathbb Z}
\newcommand{\F}{\mathbb F}
\newcommand{\cO}{\mathcal O}
\newcommand{\hh}{\widehat h}
\DeclareMathOperator{\Nm}{N}
\DeclareMathOperator{\Gal}{Gal}
\DeclareMathOperator{\Sel}{Sel}
\DeclareMathOperator{\End}{End}
\DeclareMathOperator{\Hom}{Hom}
\DeclareMathOperator{\tors}{tors}
\DeclareMathOperator{\Cl}{Cl}
\DeclareMathOperator{\GL}{GL}
\DeclareMathOperator{\Br}{Br}

\DeclareMathOperator{\im}{im}
\newcommand{\htF}{h_{\mathrm F}}
\newcommand{\cB}{\mathcal B}
\hypersetup{pdftitle={Hilbert's tenth problem over number fields},pdfauthor={Manjul Bhargava and Ashay Burungale}}
\title{Hilbert's tenth problem over number fields}
\author{Manjul Bhargava}
\address{Department of Mathematics, Princeton University, Princeton, NJ 08544, USA}
\email{bhargava@math.princeton.edu}
\author{Ashay Burungale}
\address{Department of Mathematics, The University of Texas at Austin, Austin, TX 78712, USA}
\email{ashayk@utexas.edu}
\date{December 13, 2026}
\subjclass[2020]{Primary 11U05; Secondary 03D35, 11B25, 11F41, 11F80, 11G05, 11G18, 11G50}
\keywords{Hilbert's tenth problem, Diophantine definitions, number fields, height inequalities, Shimura curves}
\begin{document}
\raggedbottom
\brokenpenalty=10000
\lefthyphenmin=2
\righthyphenmin=3
\hyphenation{OpenAI}
\begin{abstract}
We prove that $\Z$ is a Diophantine subset of every number field $K$. Consequently, a subset of $K^r$ is Diophantine over $K$ if and only if it is recursively enumerable. When $K$ has a real embedding, there is a polynomial of total degree at most four with integer coefficients whose zero set over any subring of $K$ containing $1$ projects onto $\Z$ under the first coordinate. We also show that Hilbert's tenth problem has a negative answer over every non-zero finitely generated commutative $\Q$-algebra.

We construct a Diophantine model of the Eisenstein integers on an elliptic curve with complex multiplication over an auxiliary extension of $K$, and identify the integers represented by its points with elements of $K$ by approximation at a fixed finite place. An identity for cubic twists gives congruences that test squaring in the model at primes attached to auxiliary parameters in $K$, and a constellation theorem for prime elements of number fields provides the required primes. A height bound for these parameters shows that the tests define squaring, and hence multiplication. When $K$ is totally real, we deduce this bound from Hilbert modularity by realizing auxiliary quaternionic abelian surfaces, up to isogeny, in Jacobians of Shimura curves. For general $K$, the bound follows from the $abc$ conjecture over number fields, proved by Alp\"oge and an anonymous collaborator, with the assistance of Claude, and independently by OpenAI.
\end{abstract}
\maketitle
\setcounter{tocdepth}{1}
\tableofcontents

\section{Introduction}\label{sec:introduction}
Hilbert's tenth problem over a commutative ring $R$ asks whether there exists an algorithm to decide if a polynomial equation with coefficients in $R$ has a solution in $R$. A subset of $R^r$ is \emph{Diophantine over $R$} if it is the projection of the set of $R$-solutions of a finite system of polynomial equations over $R$. Davis, Putnam, Robinson and Matiyasevich (DPRM)~\cite{DPR,Mat} proved that the Diophantine subsets of $\Z^r$ are the recursively enumerable sets\footnote{A set is recursively enumerable if an algorithm lists exactly its elements, possibly with repetitions. It is recursive, or decidable, if membership can be decided by an algorithm that always terminates.}. Such sets need not be decidable, so Hilbert's tenth problem over $\Z$ has a negative answer. For a number field $K$, a Diophantine definition of $\Z$ in $K$ would reduce integer solvability to solvability over $K$.

\Needspace{7\baselineskip}
In~\cite[Thm.~A]{BB} we proved that $\Z$ is Diophantine in $\Q$. Here we extend our methods to every number field.

\begin{maintheorem}\label{thm:main}
For any number field $K$, the integers form a Diophantine subset of $K$. Consequently, Hilbert's tenth problem over $K$ has a negative answer.
\end{maintheorem}

For general $K$, our argument uses the $abc$ conjecture over number fields, proved by Alp\"oge and an anonymous collaborator, with the assistance of Claude~\cite{AACabc}, and independently by OpenAI~\cite{OAIabc}. For totally real $K$, we give an independent proof in which a height bound comes from Hilbert modularity. Sun~\cite[Thms.~1.2--1.4]{Sun} proved the cases $K=\Q(\sqrt2)$, $\Q(\sqrt3)$ and $\Q(\sqrt6)$.

We obtain the following consequences.
\begin{corollary}\label{cor:main}
Let $K$ be a number field.
\begin{enumerate}
\item A subset of $K^r$ is Diophantine over $K$ if and only if it is recursively enumerable. In particular, $\cO_K$ is Diophantine in $K$.
\item If $K$ has a real embedding, there are $m\ge1$ and a polynomial $F_K\in\Z[X,W_1,\ldots,W_m]$ of total degree at most four such that, for any subring $R\subseteq K$ containing $1$ and any $b\in R$,
\[
b\in\Z\quad\Longleftrightarrow\quad
F_K(b,w_1,\ldots,w_m)=0\text{ for some }w_1,\ldots,w_m\in R.
\]
For $b\in\Z$, the witnesses may be taken in $\Z^m$.
\item If $K$ has a real embedding, there is an integer $N_K$ with the following property. For every subring $R\subseteq K$ containing $1$, such as $\cO_K$, a ring of $S$-integers, or $K$ itself, no algorithm decides whether a polynomial with integer coefficients and total degree at most four in at most $N_K$ variables has a zero in $R$. A single many-one reduction from integer solvability works for all such $R$.
\end{enumerate}
\end{corollary}

\noindent We give these deductions in \S\ref{sec:integers}. In Part~(1), elements of $K$ are encoded by their rational coordinates in a fixed $\Q$-basis. The real embedding in Parts~(2) and~(3) allows us to clear denominators and combine the equations into one quartic (Proposition~\ref{prop:uniform-quartic}). The defining equations depend on $K$ (Remark~\ref{rem:uniform}).

We also obtain the following.
\begin{corollary}\label{cor:algebras}
For any non-zero finitely generated commutative $\Q$-algebra $A$, no algorithm decides whether a polynomial with integer coefficients has a zero in $A$.
\end{corollary}

We prove Corollary~\ref{cor:algebras} in \S\ref{ss:consequences}.\footnote{If $A$ admits a $\Q$-algebra homomorphism to a totally real number field, the proof requires only the totally real case of Theorem~\ref{thm:main}, applied to that field. This includes every $A$ with a $\Q$-point, for example a polynomial ring over $\Q$.}

\Needspace{7\baselineskip}
\subsection{Outline of the proof}\label{ss:proof-outline}
To introduce the ideas, we first discuss the totally real case. Our approach builds on the elliptic-curve construction over $\Q$ in~\cite{BB}. There, we represent integers by multiples of a fixed point of infinite order on an elliptic curve over an auxiliary number field. The group law gives addition, while congruences and a height comparison describe squaring. To pass from this model to a Diophantine definition of $\Z$ in $\Q$, we place a rational number and the represented integer in a sufficiently short real interval. A denominator bound then shows that they coincide.

Two difficulties arise in passing from $\Q$ to a totally real field $K$. An elliptic curve of rank one may gain rank under base change to $K$. The height theorem applied in~\cite[\S3]{BB} bounds the Faltings height of an auxiliary abelian surface in terms of its primes of bad reduction and ramification. It assumes isogenies to every $G_\Q$-conjugate of the surface, whereas over $K$ we only have isogenies to its $G_K$-conjugates.

We construct a module of rank one over the Eisenstein integers by cubic twisting over a suitable auxiliary field, and deduce the height bound from Hilbert modularity over $K$ and a comparison with Jacobians of Shimura curves. The cubic twists also give congruences in residue fields that describe squaring. Finally, a formal-group argument at a fixed finite place and the product formula identify integer indices with their values in $K$; no denominator bound is needed.

The elliptic-curve construction applies over any number field satisfying the height hypothesis in \S\ref{ss:height-criterion}. Put $\cO=\Z[\zeta_3]$, where $\zeta_3$ is a primitive cube root of unity. Over a quadratic extension $M$ of $K(\zeta_3)$, with non-trivial automorphism $\sigma$, we construct
\[
E_a:y^2=x^3+a^2,\qquad [\zeta_3](x,y)=(\zeta_3x,y),
\]
with $a\in\cO_M$, such that a fixed multiple $\Gamma$ of $E_a(M)$ is a free $\cO$-module of rank one (\S\ref{ss:cm-module}). In a fixed $K$-basis of $M$, the group $\Gamma$ is Diophantine over $K$. Choose $P_0$ with $\Gamma=\cO P_0$. We represent $n\in\cO$ by the point $[n]P_0$, and call $n$ its \emph{index}. Since $2uv=(u+v)^2-u^2-v^2$, it suffices to define squaring on the indices (Proposition~\ref{prop:index-arithmetic}).

\noindent \textbf{Heights} (\S\ref{sec:height}). For a finite set $\Theta\subset K$, consider the primes, outside a fixed exceptional set, at which $v(T-\theta)$ is positive and odd for some $\theta\in\Theta$. We call them \emph{contact primes} and write $D_\Theta(T)$ for the product of their absolute norms. For totally real $K$ of degree greater than one, we prove
\[
h(T)\ll D_\Theta(T)^{24}
\]
for a suitable set $\Theta$ of five rational numbers, under the sign, pole and splitting conditions of \S\ref{ss:height-criterion} (Proposition~\ref{prop:height}); here $h$ is the absolute logarithmic Weil height. We attach a quaternionic abelian surface to $T$ through a degree-six map to the Atkin--Lehner quotient of the Shimura curve of discriminant six. The pullback of the full level-three cover has five branch points, each of ramification index two, so the surface is defined over an extension of bounded degree unramified outside a fixed set and the contact primes. Apart from finitely many CM fibres, descent of its Tate modules gives two-dimensional representations of $G_K$ of conductor $\ll D_\Theta(T)^2$. Gee's modularity lifting theorem~\cite{Gee}, applied with a theta series of the same residual representation, shows that they are modular. This realizes the surface, up to isogeny, in the Jacobian of a compact Shimura curve of controlled level; comparing heights gives the bound for $h(T)$.

\noindent \textbf{Squaring} (\S\S\ref{ss:local-congruences}--\ref{ss:index-arithmetic}). Write $n_0=1$, $P_j=[n_j]P_0$ and $\Delta=n_1^2-n_2$. At a place $w\nmid6a\sigma(a)$, we consider decompositions $[3]P_j=U_j+V_j$ in $\Gamma$, with $U_0,V_0\ne0_E$, such that $U_j$ reduces to the identity on $E_a$ and $\sigma(V_j)$ on $E_{\sigma(a)}$. If the ratios $Z(U_j)/Z(U_0)$ and $Z(\sigma(V_j))/Z(\sigma(V_0))$ of the formal parameter $Z=-x/y$ agree modulo $w$, both are congruent to $n_j$, and the corresponding squaring congruence is equivalent to $\Delta\equiv0\pmod w$ (Lemma~\ref{lem:local-congruences}). Conversely, suppose that the reductions of $E_a$ and $E_{\sigma(a)}$ at $w$ are non-trivial cubic twists, with Frobenius endomorphisms $\pi$ and $\xi\pi$ for a cube root of unity $\xi\ne1$. If $\Delta\equiv0\pmod w$, the identity
\[
(1-\xi)(1-\pi)+(1-\xi^{-1})(1-\xi\pi)=3
\]
supplies such decompositions, since the two summands annihilate the respective groups of points over the residue field.

For $T\in K$, requiring the local congruences at all contact primes of $T$ gives a Diophantine condition $\mathcal C(P_1,P_2;T)$ (Definition~\ref{def:global-condition}); here we apply a predicate excluding negative odd valuations~\cite[Thm.~A]{BBph} (Lemma~\ref{lem:odd}). If this condition holds and $\Delta\ne0$, every contact prime of $T$ lies above a prime divisor of $\Nm_{\Q(\zeta_3)/\Q}(\Delta)$. Enlarging $\Theta$ by integer translates reduces the exponent in the height bound and gives $h(T)\ll|\Delta|^{1/2}$ (Lemma~\ref{lem:height-exponent}). Suppose that $\mathcal C(P_1,P_2;T)$ holds for $T=s$ and for $T=s+\beta$, where $s\in K$ and $\beta$ runs through the $K$-coordinates\footnote{We extend $1/x$ by zero at the identity.} of $1/x([k]P_1)$ and $1/x([k]P_2)$ for a fixed large integer $k$. If $\Delta\ne0$, the heights of these coordinates are bounded by a constant multiple of $\max(|n_1|,|n_2|)$, independent of $k$. This contradicts the growth of the canonical height of $[k]P_j$ with $k$. Hence $n_2=n_1^2$.

Conversely, if $\Delta=0$, Proposition~\ref{prop:global-congruences} gives a common shift $s$ satisfying these conditions, such that the contact primes of each shifted parameter are generated by prime elements of a prescribed splitting type. These prime elements come from the constellation theorem of Kai, Mimura, Munemasa, Seki and Yoshino~\cite{Kai}: after clearing denominators, the numerators of all the factors $s+\beta-\theta$, $\theta\in\Theta$, can be placed in a single constellation (Lemma~\ref{lem:contact-parameters}).

\noindent \textbf{The integers} (\S\ref{ss:embedded-integers}). Since $\Z$ is Diophantine in $\cO$~\cite{Den75}, we may quantify over points of integer index. For a positive integer $m$ and $b\in K$, the same conditions at $T=s$ and $T=s+b$, applied to the points of indices $0$ and $m$, for which $\Delta=-m$, give $h(b)\ll\sqrt m$. By the expansion $Z([n]V)=nZ(V)+O(Z(V)^2)$, the congruence $Z([n]V)\equiv bZ(V)\pmod{Z(V)^2}$ gives $w(b-n)\ge m$ when $V$ lies deep enough in the formal group at a fixed finite place $w$. If $b\ne n$, the product formula contradicts these bounds for sufficiently large $m\ge|n|$.

\Needspace{7\baselineskip}
\subsection{A height criterion for Hilbert's tenth problem}\label{ss:height-criterion}
In the approach just outlined, the assumption that $K$ is totally real enters only in the height estimate. The Diophantine construction itself gives a criterion over an arbitrary number field.

The auxiliary parameters may be chosen positive at every real place, with prescribed poles and with all contact primes splitting in a fixed extension. It is enough to have the bound on this restricted set. Any fixed power of the product of the norms of the contact primes suffices, since integer translates reduce the exponent (Lemma~\ref{lem:height-exponent}).

Let $K$ be a number field. Fix a finite set $\Theta\subset K$ of \emph{marks} containing zero, a finite Galois extension $H/K$, and a finite set $S_0$ of finite places outside which the marks are integral and have distinct reductions.

\begin{definition}[Contact primes]\label{def:contact}
For $T\in K\setminus\Theta$, a \emph{contact prime} is a finite place $v\notin S_0$ such that $v(T-\theta)$ is positive and odd for some $\theta\in\Theta$. Define
\[
D_\Theta(T)=\prod_{v\text{ a contact prime of }T}\Nm v,
\]
where $\Nm v=\#k_v$ is the absolute norm.
\end{definition}

\Needspace{7\baselineskip}
Fix $S_{\mathrm p}\subseteq S_0$ and positive integers $b_v$ for $v\in S_{\mathrm p}$, the prescribed lower bounds on pole depths.

\begin{definition}[Admissible parameters]\label{def:admissible}
A parameter $T\in K\setminus\Theta$ is \emph{admissible} if
\begin{enumerate}
\item $\tau(T)>0$ for each embedding $\tau:K\hookrightarrow\mathbb R$;
\item $v(T)\le-b_v$ for each $v\in S_{\mathrm p}$;
\item every contact prime of $T$ splits completely in $H/K$.
\end{enumerate}
\end{definition}

\Needspace{7\baselineskip}
\begin{maintheorem}\label{thm:criterion}
Let $K$ be a number field. Suppose that, for some data $\Theta,H,S_0$ and pole bounds as above, there are $C,\kappa>0$ such that
\begin{equation}\label{eq:height}
h(T)\le C D_\Theta(T)^\kappa
\end{equation}
for any admissible $T\in K$. Then $\Z$ is Diophantine in $K$.
\end{maintheorem}

Proposition~\ref{prop:height} proves~\eqref{eq:height} with five rational marks and $\kappa=24$ for totally real $K$ of degree greater than one. Over an arbitrary number field, Lemma~\ref{lem:abc-height} deduces a logarithmic bound from the $abc$ conjecture over $K$, in the form $abc_K$ of \S\ref{sec:consequences}, giving the following consequence of the criterion.

\begin{corollary}\label{cor:abc}
If the $abc$ conjecture holds over a number field $K$, then $\Z$ is Diophantine in $K$.
\end{corollary}

The two independent proofs of the $abc$ conjecture over number fields~\cite{AACabc,OAIabc} establish the hypothesis of Corollary~\ref{cor:abc}, and hence Theorem~\ref{thm:main} for arbitrary $K$. The deduction is in \S\ref{sec:consequences}.

\subsection{Relation to other works}
Robinson gave first-order definitions of $\Z$ in $\Q$~\cite{Rob49} and in every number field~\cite{Rob59}; Rumely~\cite{Rumely} studied uniform definability over global fields. Over $\Q$, Poonen~\cite{Poo09} later obtained a universal-existential definition, and Koenigsmann~\cite{Koe16} a universal one.

Pheidas~\cite{Phe00} proposed an approach to Hilbert's tenth problem over $\Q$ based on rational points on elliptic curves and Diophantine conditions controlling odd valuations. Poonen~\cite{Poo03} constructed Diophantine models over large subrings of $\Q$ using rank-one elliptic curves and approximation; Poonen--Shlapentokh~\cite{PS05} obtained an analogue over number fields admitting an elliptic curve of rank one. OpenAI~\cite{OAI} later proposed an elliptic-curve approach over $\Q$ based on a comparison with a conjugate curve. In~\cite{BB}, we obtained a Diophantine definition of $\Z$ in $\Q$ from this comparison, a criterion for square denominators~\cite[Lemma~2.2]{BB}, and a height bound. Squaring in that construction is expressed by higher-order congruences for quadratic twists; here the cubic-twist identity gives congruences in the residue field.

For rings of integers, Denef--Lipshitz~\cite{DL78} conjectured that $\Z$ is Diophantine in $\cO_K$ for any number field $K$, and Denef~\cite{Den80} proved this for totally real $K$. Pheidas~\cite{Phe88} and Shlapentokh~\cite{Shl89} treated fields with exactly one pair of complex embeddings; see~\cite{ShlBook} for further cases. Poonen~\cite{Poo02} showed how to transfer Diophantine definitions between rings of integers when an elliptic curve retains rank one in the extension. Koymans--Pagano~\cite[Thm.~1.2]{KP} and Alp\"oge, Bhargava, Ho and Shnidman~\cite[Cor.~1.2]{ABHS} recently proved the Denef--Lipshitz conjecture independently. Their proofs rely on rank stability in quadratic extensions for elliptic curves and abelian varieties, respectively. Koymans--Pagano~\cite[Thm.~1.1]{KP} also proved undecidability over every infinite finitely generated $\Z$-algebra, allowing coefficients in the ring. Corollary~\ref{cor:algebras} is the analogue for $\Q$-algebras, with integer coefficients.

For the problem over $K$ itself, Pasten--Vidaux~\cite[Thm.~1.1 and Cor.~1.2]{PV} used conditions on odd valuations and the truncated height inequality on $\mathbb P^1$ to prove, under $abc_K$, that $\Z$ is Diophantine in $K$ if there is an elliptic curve $E/\Q$ with $0<\operatorname{rank}E(\Q)=\operatorname{rank}E(K)$. In particular, their result covers every quadratic field.

In place of an elliptic curve over $\Q$ whose rank does not grow in $K$, we construct a free rank-one $\cO$-module of points over an auxiliary extension of $K$. The local tests rest on~\cite[Thm.~A]{BBph}, which provides, over each number field, a Diophantine predicate containing $\Z$ whose elements have no negative odd valuations. Applying it to the coefficients of a norm polynomial gives a predicate containing the full ring of integers (Lemma~\ref{lem:no-odd-poles}), and hence a Diophantine description of the congruences at the contact primes (Lemma~\ref{lem:odd}). Since the rest of the construction requires only the height hypothesis of Theorem~\ref{thm:criterion}, Corollary~\ref{cor:abc} removes the rank hypothesis of~\cite{PV}. The height estimate concerns parameters in $K$, so $abc_K$ suffices even though the elliptic curve is defined over an auxiliary extension.

After completing this paper, we became aware of the AI-generated documents~\cite{Jaswal,Ryan}. We have not examined their arguments.

\subsection*{Notation}
For a number field $F$, write $\cO_F$ for its ring of integers, $G_F=\Gal(\overline F/F)$ for its absolute Galois group, and $\Cl(F)$ for its ideal class group. At a finite place $v$, write $F_v$ for the completion, $\cO_{F,v}=\{x\in F:v(x)\ge0\}$ for the valuation ring in $F$, and $k_v$ for its residue field. We normalize $v$ to have value group $\Z$, put $v(0)=+\infty$, and write $\Nm v=\#k_v$.

We write $h$ for the absolute logarithmic Weil height, $\hh$ for the canonical height on an elliptic curve, and $\htF$ for the stable Faltings height. Implied constants may depend on the ground field and the auxiliary data fixed in each argument. In \S\ref{sec:height} they are uniform in the parameter and its fibre; in \S\S\ref{sec:square}--\ref{sec:integers} they are uniform in the indices and parameters. Equations over a finite extension of $K$ are expressed over $K$ in a fixed basis. Over a field, a condition $a\ne0$ is expressed by $aw=1$, and a disjunction of polynomial equalities by a product. When $K$ has a real embedding, total positivity is expressed by being a non-zero sum of four squares~\cite{Siegel}.

\subsection*{Use of AI tools}
The second author used ChatGPT and Claude for proofreading of this paper.

\subsection*{Acknowledgements}
We are grateful to Benedict Gross, Peter Sarnak, Christopher Skinner, Ye Tian, and Don Zagier for many inspiring discussions over the years.
This work was partially supported by NSF grants DMS-1001828 and DMS-2302064.

\section{A height estimate for five points}\label{sec:height}
Throughout this section, $K$ is a totally real field of degree $d>1$. We begin by proving the height estimate~\eqref{eq:height} for suitable data in Definitions~\ref{def:contact} and~\ref{def:admissible} (Proposition~\ref{prop:height}), which gives the hypothesis of Theorem~\ref{thm:criterion} for $K$.

\begin{proposition}\label{prop:height}
There are five rational marks and choices of these data such that, for some $C>0$,
\[
h(T)\le C D_\Theta(T)^{24}\qquad(T\text{ admissible}).
\]
\end{proposition}

Following~\cite{vK21}, we attach a quaternionic abelian surface to $T$, realize it up to isogeny in a Jacobian, and then compare heights. Descent of the Tate modules is based on~\cite[Prop.~7.2]{vKK23}\footnote{Their Proposition~7.2 allows a general base field. The non-CM height theorem~\cite[Thm.~7.1(i)]{vKK23} assumes isogenies to every $G_\Q$-conjugate; here the marked fibres come with $G_K$-isogenies.}. Over $K$, the required Jacobians come from compact Shimura curves, as in~\cite[\S4 and Lemma~3.2]{Alp21} for odd-degree totally real fields. The bounds are uniform in $T$ because the degrees of definition are bounded, the exceptional sets are fixed, and the squares of the scalar corrections lie in a fixed finite list of characters.

\subsection{The Shimura curve}\label{ss:marked-quotient}

Let $B=(2,-3)_{\Q}$ be the indefinite quaternion algebra of discriminant six, with a fixed maximal order. The quotient of its Shimura curve by the Atkin--Lehner involutions has a rational coordinate $j$ with stabilizer orders $4,6,2$ at $0,\infty,-16/27$; see~\cite[\S3.1]{Elkies} for the signature and~\cite[Thm.~3.10 and Cor.~3.11]{BG} for the moduli coordinate. Put
\begin{equation}\label{eq:shimura-map}
X=z^2,\qquad j=\frac{16X^2}{(X-4)^3},\qquad P(z)=(z^2-1)(z^2-4).
\end{equation}
The pullback removes part of the stabilizer at each elliptic point. The local degree is the multiplicity of the displayed rational map; the remaining stabilizer has order equal to the old order divided by its greatest common divisor with this multiplicity. We obtain
\[
\begin{array}{c|c|c|c}
z&j&\text{local degree}&\text{remaining stabilizer order}\\ \hline
0&0&4&1\\
\infty&0&2&2\\
\pm2&\infty&3&2\\
\pm1&-16/27&1&2\\
z^2=-8&-16/27&2&1.
\end{array}
\]
The pullback has five marked points\footnote{A degree-$n$ covering in the orbifold sense from a curve of genus zero with exactly $m$ orbifold points, all of order two, satisfies $2-m/2=-n/12$. Thus $m\ge5$; here $n=6$ and $m=5$.} $\mathcal C=\{\infty,\pm1,\pm2\}$, each of order two. The identity
\begin{equation}\label{eq:axis-squareclass}
27j+16=\frac{16(X-1)(X+8)^2}{(X-4)^3}
\end{equation}
shows that the squareclass of $-(27j+16)$ is $-P(z)$.

We fix the polarized datum underlying this quotient. Write
\[
\mathscr O=\Z[\mathbf i,(1+\mathbf j)/2],\qquad
\mu=2\mathbf j+\mathbf i\mathbf j,\qquad
E_0(x,y)=\operatorname{Trd}(\mu^{-1}x\bar y),
\]
where $\mathbf i^2=2$, $\mathbf j^2=-3$ and $\mathbf i\mathbf j=-\mathbf j\mathbf i$. Here $\operatorname{Trd}$ and $\operatorname{Nrd}$ denote reduced trace and norm, and $\bar y$ is quaternion conjugation. The alternating form $E_0$ is integral and unimodular on $\mathscr O$~\cite[Lemma~5.1]{Sun}. On the positive Shimura component it defines a principal polarization, whose Rosati involution we fix throughout.

\begin{definition}[Marked quaternionic datum]\label{def:marked-quaternionic}
A \emph{marked quaternionic datum} is a quadruple $(A,\iota,\lambda,\alpha)$ consisting of an abelian surface $A$, an action $\iota:\mathscr O\hookrightarrow\End(A)$, a principal polarization $\lambda$ inducing the fixed Rosati involution, and an $\mathscr O$-linear frame
\[
\alpha:\mathscr O/3\mathscr O\xrightarrow{\sim}A[3]
\]
compatible with the Weil pairing up to similitude.
\end{definition}

Let $\mathscr X(3)$ be the corresponding canonical cover with polarization, endomorphism and level structure (PEL). We include both similitude components, so that no primitive cube root of unity needs to be chosen in the base field; the fields of constants of the components of the normalized pullback will be included in $H$. This moduli problem with full level three is fine: a polarized $\mathscr O$-linear automorphism fixing the frame has finite order and acts trivially modulo three on the Tate module, hence is the identity. To construct it, first add auxiliary full level five and then quotient by changes of the level-five frame, keeping the level-three frame. The cover carries a universal abelian scheme. Its canonical model and level maps are those of the PEL construction~\cite[Rem.~5.29, Thm.~8.17 and \S14]{Milne}. The normalizer acts by transporting the polarized action and the frame, as in Molina~\cite[(4.1) and Thm.~4.2]{Molina}.

At three, put $D_3=B\otimes\Q_3$ and $\Lambda=\mathscr O\otimes\Z_3$. Write $R_b$ for right multiplication by $b$. For a normalizer element $n\in D_3^\times$, the map $R_{n^{-1}}:\Lambda\to\Lambda n^{-1}$ is an isomorphism of left $\Lambda$-modules; this transports the level structure integrally~\cite[Rem.~3.2 and (4.1)]{Molina}. When $n$ is a unit, the two lattices coincide and the map reduces on $\Lambda/3\Lambda$.

Let $\mathscr G$ be the quotient of the finite-adelic normalizer of $\widehat{\mathscr O}$ in $(B\otimes\mathbb A_f)^\times$ by $\mathbb A_f^\times$ and the principal congruence subgroup $\ker\bigl(\widehat{\mathscr O}^\times\to(\mathscr O/3\mathscr O)^\times\bigr)$. It acts on $\mathscr X(3)$ by normalizer correspondences defined over $\Q$.

\Needspace{13\baselineskip}
\begin{lemma}\label{lem:marked-datum}
Over the complement of the three branch values on the $j$-line, the geometric fibres of $\mathscr X(3)$ are torsors for $\mathscr G$, a group of order $144$. Its marking kernel is $(\mathscr O/3\mathscr O)^\times/\{\pm1\}$, of order $36$, and its unmarked quotient is the Atkin--Lehner group $\langle w_2,w_3\rangle$.

At a non-CM point $x$ above $j(z)$, let $L_0$ be the splitting field over $K$ of this fibre. The fibre $A=A_x$, its marked action and polarization, and its three-torsion are defined over $L_0$, with $[L_0:K]\mid144$. For $g\in\Gal(L_0/K)$ there are $B$-linear quasi-isogenies
\[
\mu_g:{}^gA\longrightarrow A,\qquad
\mu_g^*\lambda=m_g\,{}^g\lambda,\qquad m_g\in\Q_{>0},
\]
chosen from fixed normalizer correspondences. The space of $B$-linear quasi-homomorphisms between these fibres has dimension one over $\Q$.

\end{lemma}
\begin{proof}
The torsor assertion follows from the normalizer action on the PEL tower~\cite[Rem.~5.29]{Milne}, the moduli description~\cite[\S3]{Molina}, and the calculation at full level three~\cite[Lemmas~5.3 and~8.1]{Sun}. The local maximal order $\Lambda$ has maximal ideal $\mathfrak P$, residue field $\F_9$, and $3\Lambda=\mathfrak P^2$. So $\Lambda/3\Lambda$ has $81$ elements, of which the $9$ in $\mathfrak P/3\Lambda$ are non-units. The unit group modulo three has order $72$, giving the marking degree $36$ after dividing by $\{\pm1\}$. The marking kernel changes only the level-three frame; forgetting it gives the Atkin--Lehner quotient, of order four.

This simply transitive action is defined over $\Q$ and commutes with Galois. Identifying the fibre with $\mathscr G$, we see that Galois acts by right translations. An element fixing one point fixes all its normalizer translates, hence the entire fibre. So one marked point already defines the splitting field, and $[L_0:K]\mid144$. The rationality assertion follows from the existence of a universal object at this fine level.

The polarized normalizer correspondences transport both the action and the polarization. In particular, $\mu_g$ intertwines ${}^g\iota$ with $\iota$, and its pullback polarization is a positive rational multiple of ${}^g\lambda$. The normalizer quotient at this level is finite, so representatives can be chosen with degrees and multipliers in fixed finite lists, as in~\cite[Lemma~3.2]{BB}.

We record this compatibility on the torsion frame for the transition needed later. Put $\gamma=1+\mathbf i+\mathbf j$ and $u_\gamma=\iota(\gamma)$. The transported data are
\begin{equation}\label{eq:marked-transition}
\begin{aligned}
\iota_\gamma(a)&=u_\gamma^{-1}\iota(a)u_\gamma,&
\lambda_\gamma&=\tfrac12u_\gamma^*\lambda,\\
\alpha_\gamma(x)&=u_\gamma[3]^{-1}\alpha(x\gamma^{-1}),&
\alpha^{-1}u_\gamma[3]\alpha_\gamma&=R_{\gamma^{-1}}.
\end{aligned}
\end{equation}
Here $u_\gamma\iota_\gamma(a)=\iota(a)u_\gamma$ and $u_\gamma^*\lambda=2\lambda_\gamma$. The normalized polarization is integral and principal: $\gamma^{-1}\mu\gamma=3\mathbf i+4\mathbf j-2\mathbf i\mathbf j$ gives an integral alternating form of determinant one. The level transition for $\alpha_\gamma$ in~\eqref{eq:marked-transition} is given by multiplication on the right, as in Molina~\cite[(4.1)]{Molina}. Since $\deg u_\gamma=4$, the map $u_\gamma[3]$ is invertible and the identity holds on the actual three-torsion groups~\cite[Lemma~5.6]{Sun}.

Since $\End^0(A_{\overline K})=B$, the $B$-linear endomorphism algebra is its centre $\Q$. This proves the one-dimensionality. Galois over $L_0$ acts by a sign on the free rank-one $\Z$-module of $B$-linear homomorphisms between these fibres. Let $f$ be a generator. Both three-torsion groups are rational over $L_0$, so the restriction of $f$ to three-torsion is Galois-fixed. A sign $-1$ would make $2f$ vanish there, and hence $f$ itself vanish there, since three is odd. Then $f$ would factor through $[3]$, contradicting primitivity. Thus these homomorphisms are defined over $L_0$.
\end{proof}

Let $\mathscr Y$ be the normalization of the pullback of $\mathscr X(3)$ to the $z$-line under~\eqref{eq:shimura-map}. Choose a finite Galois extension $H/K$ containing $\sqrt{-1}$, the fields of constants of the components of $\mathscr Y_K$, and the residue fields of all points of $\mathscr Y_K$ above $\mathcal C$. Away from the branch locus its fibre over $z$ is the original fibre over $j(z)$.

Choose a sufficiently large prime $q_0>5$, congruent to $3\pmod4$, split completely in the normal closure of $K$, and away from ramification in $H$, the bad primes of both fixed covers, and the exceptional primes in~\cite[\S3 and Thm.~4.1]{KLN} for each cover. Chebotarev gives such primes: complex conjugation on the compositum of the totally real normal closure with $\Q(\sqrt{-1})$ is trivial on the former and non-trivial on the latter. Choose a larger prime $q_1$, unramified in $K$ and outside the same fixed bad set. Fix $v_0\mid q_0$, $v_1\mid q_1$, and put $z_*=1+q_1/q_0>2$. The place $v_0$ will give local residual irreducibility and, in even degree, a supercuspidal component; $v_1$ will ensure irreducibility after restriction to $K(\zeta_3)$.

Let $S_0$ contain the places over $2,3,5,q_0,q_1$, the places ramifying in $H$, prime ideals generating $\Cl(K)$, and all bad and exceptional places just excluded. For $v\notin S_0$, a contact with a finite mark $a$ has order $v(z-a)>0$; a contact with infinity has order $-v(z)>0$. An \emph{odd contact} is one of odd order. Let $D_z$ be the product of $\Nm v$ over the odd contact primes, and require them to split in $H$.

\begin{samepage}
\begin{lemma}\label{lem:five-marks}
Let
\[
\Theta=\{0\}\cup\{1/(a-z_*):a\in\{\pm1,\pm2\}\}.
\]
For $T\in K\setminus\Theta$, put $z=z_*+1/T$. After enlarging $S_0$ by a fixed set, these five rational marks satisfy $D_\Theta(T)=D_z$ and $h(T)=h(z)+O(1)$. If $T$ is totally positive and has pole depths at least one and two at $v_0$ and $v_1$, respectively, then $P(z)$ is totally positive and
\[
v_0(z)=-1,\qquad v_0(j)=2,\qquad
P(z)/z^4\in K_{v_0}^{\times2},\qquad v_1(P(z))=1.
\]
\end{lemma}
\end{samepage}
\begin{proof}
The substitution $z=z_*+1/T$ sends the five stated rational marks to $\mathcal C$. Away from a fixed finite set it preserves contact orders, giving $D_\Theta(T)=D_z$; also $h(T)=h(z)+O(1)$. Total positivity gives $z>z_*>2$ and hence $P(z)>0$ at every real place.

The prescribed poles give $v_0(z-z_*)\ge1$ and $v_1(z-z_*)\ge2$. Since $v_0(z_*)=-1$, we obtain $v_0(z)=-1$, $v_0(j)=2$, and
\[
P(z)/z^4=(1-z^{-2})(1-4z^{-2})\in K_{v_0}^{\times2}.
\]
At $v_1$, we have $v_1(z-1)=1$, so $v_1(P(z))=1$.
\end{proof}

These marks and admissibility conditions are fixed for the rest of the section. For admissible $T$, the value $j(z)$ avoids the three branch values: $z>z_*>2$ at every real place excludes $z=0$ and $z^2=-8$, while $T\notin\Theta$ excludes $z\in\mathcal C$. The valuations at $v_0$ and $v_1$ are independent of the parameter and determine two different inertia actions on the residual representation in \S\ref{ss:residual-modularity}.

\subsection{Descent of the Tate modules}\label{ss:tate-descent}
There are only finitely many CM points on the fixed Shimura quotient of degree at most $d$. Indeed, a lift to the fixed canonical Shimura curve has degree bounded by a fixed multiple of $d$. Shimura reciprocity~\cite[\S43.8.2]{Voight} bounds the class number of its imaginary quadratic order in terms of this degree. Only finitely many such orders occur, each giving a finite set of CM points. Since $j(z)\in K$ and $z\mapsto j$ is finite, the admissible parameters $T$ with CM fibres also form a finite set. Their heights are absorbed into the constant of Proposition~\ref{prop:height}, since $D_\Theta(T)\ge1$.

We may therefore suppose that the fibre is non-CM. Choose a point $x$ of the fixed marking cover above $j(z)$ and put $A=A_x$. Then $A$ is geometrically simple and $\End^0(A_{\overline K})=B$. Let $L_0/K$ be the splitting field of this fibre; its degree is uniformly bounded.

Let $T_\ell(A)$ denote the covariant Tate module and put $V_\ell(A)=T_\ell(A)\otimes_{\Z_\ell}\Q_\ell$. Write $I_v$ for inertia and $\operatorname{Fr}^{\mathrm{ar}}_v$ for arithmetic Frobenius; $\operatorname{Fr}^{\mathrm{geo}}_v$ is its inverse. Undecorated Frobenius is arithmetic.

Outside $S_0$, the cover $\mathscr Y_K$ has tame specialization, and its geometric inertia at each of the five marks has order two. Locally, the ramified part of the cover has the form $u\mapsto u^2$. The ramification index at a contact of order $r$ is $2/\gcd(2,r)$. Specialization is unramified at even contacts and away from the marks. Consequently $L_0/K$ ramifies only at $S_0$ and the odd contacts.

\begin{lemma}\label{lem:potential-good}
The surface $A$ has potentially good reduction at each finite place. After good reduction at a place above three, its $3$-divisible group has no slope-zero part.
\end{lemma}
\begin{proof}
After semistable reduction~\cite[Exp.~IX, Thm.~3.6]{SGA7}, any non-zero toric part has dimension at most two, and its rational character group would give an embedding of the division algebra $B$ into $M_t(\Q)$ for $1\le t\le2$, which is impossible. Above three there is no slope-zero part after good reduction: the rational Tate module of the \'etale part would be a non-zero module over the division algebra $B\otimes\Q_3$, hence would have $\Q_3$-dimension at least four. The \'etale height of a three-divisible group of an abelian surface is at most two, so this is impossible.
\end{proof}

Since $A[3]$ is rational over $L_0$, the finite inertia action at a place not above three is trivial modulo three and hence trivial. By Lemma~\ref{lem:potential-good} and the good reduction criterion~\cite[Thm.~1]{ST}, the surface $A$ has good reduction over $L_0$ away from three, and so extends to an abelian scheme over $\operatorname{Spec}\cO_{L_0}[1/3]$.

The marked quasi-isogenies identify the Tate modules of conjugate fibres up to rational scalars. Normalizing by the polarization multipliers reduces the discrepancy in composition to a sign, which we remove by a scalar cochain.

\begin{proposition}\label{prop:tate-descent}
There are a fixed finite set $S_1$, a Galois extension $L'/K$ containing $L_0$ of uniformly bounded degree, and a finite-order character $\chi$ chosen from a fixed finite list, with the following properties. The extension $L'/K$ is unramified outside $S_1$ and the odd contacts. For each $\ell$ there is a finite coefficient field $E_\ell/\Q_\ell$ over which the Tate modules descend to compatible $B$-linear representations $R_\ell$ of $G_K$, with two-dimensional constituents $r_\ell$ satisfying
\begin{equation}\label{eq:descent}
R_\ell\simeq r_\ell^{\oplus2},\qquad
R_\ell|_{G_{L'}}\simeq V_\ell(A)\otimes_{\Q_\ell}E_\ell,\qquad
\det r_\ell=\chi_\ell\chi^{-1}.
\end{equation}
Here $\chi_\ell$ denotes the cyclotomic character.
\end{proposition}
\begin{proof}
\emph{The sign cocycle.} Choose the intertwiners $\mu_g$ of Lemma~\ref{lem:marked-datum} with $\mu_1=1$. By one-dimensionality,
\[
\mu_g\,{}^g\mu_h=c(g,h)\mu_{gh}\qquad(c(g,h)\in\Q^\times).
\]
The polarization multipliers satisfy $m_gm_h=c(g,h)^2m_{gh}$. Since $\dim A=2$, we have $\deg\mu_g=m_g^2$.

Choose the positive real square roots of the $m_g$ in a common number field, and enlarge each coefficient field to contain their images. After replacing $\mu_g$ by $\nu_g=m_g^{-1/2}\mu_g=(\deg\mu_g)^{-1/4}\mu_g$, we have $\nu_g\,{}^g\nu_h=\epsilon(g,h)\nu_{gh}$, with $\epsilon(g,h)=c(g,h)/|c(g,h)|\in\{\pm1\}$. We take $\nu_1=1$. Scalar coefficient groups carry the trivial Galois action, so that $\delta\beta(g,h)=\beta(g)\beta(h)\beta(gh)^{-1}$.

\emph{The Brauer class.} The class of $\epsilon$ in $\Br(K)[2]$ vanishes outside $S_0$ and the real places. At a finite place where $L_0$ is unramified, its inflation factors through the procyclic unramified Galois group, whose $H^2$ with these coefficients vanishes.

At an odd contact splitting in $H$, work on a component of $\mathscr Y_K$ over its field of constants, where its function field is regular and Galois. Both this constant extension and the residue-field extension at the corresponding mark split locally. The odd contact multiplicity is coprime to the inertia order two, so~\cite[Thm.~4.1(1)]{KLN} identifies the specialized decomposition group with the geometric inertia group $C_2$. On this group the sign cocycle defines a central extension of $C_2$ by $\{\pm1\}$. If non-split, it is $C_4\to C_2$; its inflation to $G_{K_v}$ is trivial because $\sqrt{-1}\in K_v$ makes the local quadratic character lift to a quartic character. Thus the inflated Brauer class vanishes at these varying primes as well.

\emph{The descended representation.} Lemma~\ref{lem:scalar} gives a cochain $\beta$ with $\delta\beta=\epsilon$, $\beta^2=\chi$ a finite-order character chosen from a fixed finite list, and an extension $L'/K$ that is Galois, contains $L_0$, and has uniformly bounded degree. It is ramified only over a fixed set $S_1$ and the odd contacts. The operators $\beta(g)^{-1}\nu_g\circ g$ define a $B$-linear representation $R_\ell$. After extending coefficients to split $B$, write the four-dimensional space as a tensor product of the standard two-dimensional $B$-module and a two-dimensional multiplicity space. On the latter, the $B$-linear Galois action defines a representation $r_\ell$ with $R_\ell\simeq r_\ell^{\oplus2}$. On $G_{L'}$ the intertwiner is the identity and $\beta$ is trivial, giving the original Tate-module action.

\emph{The determinant.} Choose an embedding $L_0\hookrightarrow\mathbb C$. The Betti realization of the marked polarized fibre identifies $V_\ell(A)$ with $B\otimes\Q_\ell$, with alternating form $E_0$ up to scalar. The operator $q_g=\mu_g\circ g$ then acts by right multiplication. For $u\in(B\otimes\Q_\ell)^\times$ we have
\[
E_0(xu,yu)=\operatorname{Nrd}(u)E_0(x,y).
\]
The Weil pairing is multiplied by $m_g\chi_\ell(g)$ under $q_g$, so its reduced norm, which is its determinant on the multiplicity space, equals $m_g\chi_\ell(g)$. Multiplication by $m_g^{-1/2}$ removes $m_g$ from the determinant, leaving $\chi_\ell(g)$; division by $\beta(g)$ then multiplies it by $\beta(g)^{-2}=\chi(g)^{-1}$.

\emph{Compatibility.} All normalizing scalars and values of $\beta$ lie in a number field $E$, which we enlarge as necessary. Let $v$ be outside $S_1$ and the contact primes, let $w\mid v$ in $L_0$, and let $g$ lift arithmetic Frobenius at $v$ in the decomposition group of $w$. The surface has good reduction at $w$, as established above.

For $\ell$ different from the residue characteristic, the operator $\nu_g\circ g$ specializes to
\[
(\deg\mu_g)^{-1/4}\widetilde\mu_g\circ\operatorname{Fr}_{\Nm v}
\]
on the Tate module of the reduction. Here relative Frobenius maps the reduction to its $g$-conjugate. Before the normalizing scalar is applied, the composition is an endomorphism of the reduction, so its characteristic polynomial has rational coefficients and is independent of $\ell$. Since $R_\ell\simeq r_\ell^{\oplus2}$, it follows that
\[
\operatorname{tr}r_\ell(\operatorname{Fr}_v)
=\frac{\beta(g)^{-1}}2\operatorname{tr}(\nu_g\circ g\mid V_\ell(A))
\]
is an element of $E$ independent of $\ell$; the determinants are already specified in~\eqref{eq:descent}. The representations are therefore compatible.
\end{proof}

The coefficient extensions may be fixed in advance: the multipliers range over a finite list by Lemma~\ref{lem:marked-datum}, and the scalar cochains have bounded order by Lemma~\ref{lem:scalar}. The fields $L_0$ and $L'$ vary with bounded degree; no bound for the field of Hecke eigenvalues is needed.

\Needspace{9\baselineskip}
\begin{samepage}
\subsection{The residual representation}\label{ss:residual-modularity}
The division algebra at three gives an integral realization of $r_3$ whose residual action permutes two lines. Normalize the valuation on $D_3$ by $v_{D_3}(b)=v_3(\operatorname{Nrd}(b))$, so a uniformizer has valuation one.

\begin{lemma}\label{lem:normalized-lattice}
The normalized constituent $r_3$ preserves a lattice whose residual projective action is contained in
\[
(\F_9^\times/\F_3^\times)\rtimes\operatorname{Gal}(\F_9/\F_3),
\]
the dihedral group of order eight. A unit of the maximal order of $D_3$ preserves the two residual eigenlines separately; an element of odd division valuation interchanges them. These are the eigenspaces for the residue-field units of the unramified quadratic subfield of $D_3$.
\end{lemma}
\end{samepage}
\begin{proof}
Write $\mathscr O_{D_3}=\mathscr O\otimes\Z_3$. Identify $T_3(A)$ with the rank-one left $\mathscr O_{D_3}$-lattice $\Lambda$, lifting the chosen frame. Such a lift exists because a torsion-free rank-one module over this local maximal order is free, and its units surject onto the units modulo three.
Take $F_2=\Q_3(\mathbf i)$ and $\varpi=(1+\mathbf i)\mathbf j$. Then $F_2/\Q_3$ is unramified quadratic, $\varpi^2=3$ and $\varpi u=u^\tau\varpi$, where $\tau$ is its non-trivial automorphism. Thus $D_3=F_2+F_2\varpi$. Its maximal order is $\mathscr O_{D_3}=\cO_{F_2}+\cO_{F_2}\varpi$. Enlarge the finite coefficient field $E_3/\Q_3$ to contain $F_2$ and $\varsigma=\sqrt3$, and write $\cO_{E_3}$ for its valuation ring. On the two-dimensional multiplicity space choose the splitting $\iota_3$ given by
\[
u\longmapsto\begin{pmatrix}u&0\\0&u^\tau\end{pmatrix},\qquad
\varpi\longmapsto\varsigma S,\qquad
S=\begin{pmatrix}0&1\\1&0\end{pmatrix}.
\]
The same model applies to $D_3^{\mathrm{op}}$. For any $g\in G_K$, the rational operator $q_g=\mu_g\circ g$ on $V_3(A)$ commutes with the fixed left $D_3$-action. Since this module has rank one over $D_3$, its centralizer is $D_3^{\mathrm{op}}$, so $q_g\in(D_3^{\mathrm{op}})^\times$. Decomposing $q_g$ as a unit times a power of a division uniformizer gives
\[
r_3(g)=c_g\,\iota_3(u_g)(\varsigma S)^{a_g},\qquad
u_g\in\mathscr O_{D_3}^\times,\quad a_g\in\Z,
\]
where $c_g\in E_3^\times$. The determinant of $\iota_3(u_g)$ is a unit, and~\eqref{eq:descent} makes $\det r_3(g)$ a unit. Taking valuations in
\[
\det r_3(g)=c_g^2\operatorname{Nrd}(u_g)(-3)^{a_g}
\]
shows that $c_g\varsigma^{a_g}$ is a unit. Thus $r_3(g)$ is a unit scalar times $\iota_3(u_g)S^{a_g}$. For $u=a+b\varpi\in\mathscr O_{D_3}^\times$,
\[
\iota_3(u)=\begin{pmatrix}a&\varsigma b\\
\varsigma b^\tau&a^\tau\end{pmatrix},\qquad
\overline{\iota_3(u)}=\begin{pmatrix}\bar a&0\\0&\bar a^3\end{pmatrix},
\quad\bar a\in\F_9^\times.
\]
Here bars denote coefficient reduction. Both $\iota_3(u)$ and its inverse are integral. It follows that $\cO_{E_3}^2$ is stable under all $r_3(g)$. Projectively the reductions are diagonal or anti-diagonal, with diagonal classes parametrized by $\F_9^\times/\F_3^\times$; conjugation by $S$ is inversion. Hence the residual projective image lies in the stated dihedral group.

For a division uniformizer, normalizing the factor $\varsigma$ leaves $S$ on the multiplicity lattice, so the parity of $a_g$ records the interchange of the two residual eigenlines.
\end{proof}

The action on the two residual eigenlines of Lemma~\ref{lem:normalized-lattice} defines a character $G_K\to\{\pm1\}$, which we call the \emph{permutation character}.

\begin{lemma}\label{lem:marked-comparison}
Polarization multipliers define a character $\delta_3:\mathscr G\to\{\pm1\}$ that is trivial on the marking kernel. Its induced character on the Atkin--Lehner quotient sends $w_2$ to $1$ and $w_3$ to $-1$. Its pullback to $G_K$ is
\[
g\longmapsto(-1)^{v_3(m_g)},
\]
the permutation character of $r_3$.
\end{lemma}
\begin{proof}
A polarized normalizer transition has a multiplier well-defined modulo rational squares: its $B$-linear intertwiner is unique up to $\Q^\times$. Multiplicativity under composition shows that the parity of the three-adic valuation defines a character $\delta_3$ on $\mathscr G$. A change of the level-three frame leaves the polarization unchanged and has multiplier one, so $\delta_3$ factors through the Atkin--Lehner quotient.

The $w_2$ transition represented by $\gamma$ in~\eqref{eq:marked-transition} has multiplier two. The element $\mathbf j$, whose reduced norm is three, represents $w_3$ in the Atkin--Lehner quotient~\cite[Lemma~8.2]{Sun}. Put $u_{\mathbf j}=\iota(\mathbf j)$ and $\lambda_{\mathbf j}=\tfrac13u_{\mathbf j}^*\lambda$. This is principal: $\mathbf j^{-1}\mu\mathbf j=2\mathbf j-\mathbf i\mathbf j$, and its trace form in the ordered basis
\[
1,\quad\mathbf i,\quad(1+\mathbf j)/2,\quad(\mathbf i+\mathbf i\mathbf j)/2
\]
has zero diagonal blocks and upper right block
$\bigl(\begin{smallmatrix}-1&-1\\-1&-2\end{smallmatrix}\bigr)$.
It is integral and unimodular, so this transition has multiplier three, giving the asserted values of $\delta_3$.

Pull back along the Galois action on the torsor of Lemma~\ref{lem:marked-datum}; a character also defines a character on the opposite group. Proposition~\ref{prop:tate-descent} gives, for $q_g=\mu_g\circ g$,
\[
v_{D_3}(q_g)=v_3(\operatorname{Nrd}(q_g))
=v_3(m_g\chi_3(g))=v_3(m_g).
\]
By Lemma~\ref{lem:normalized-lattice}, the residual action interchanges the two lines if and only if this valuation is odd. Hence the pulled-back character is the permutation character of $r_3$.
\end{proof}

\begin{lemma}\label{lem:residual-representation}
For a suitable stable lattice, the residual representation $\bar r_3$ has the following properties.
\begin{enumerate}
\item Its projective image is contained in the dihedral group of order eight. The inverse image in $G_K$ of the subgroup preserving the two residual eigenlines separately is $G_{K_z}$, where
\[
K_z=K\bigl(\sqrt{-P(z)}\bigr)
\]
is a CM quadratic extension of $K$.
\item The restrictions $\bar r_3|_{G_{K_{v_0}}}$ and $\bar r_3|_{G_{K(\zeta_3)}}$ are absolutely irreducible.
\end{enumerate}
\end{lemma}
\begin{proof}
By Lemma~\ref{lem:marked-comparison}, the permutation character is $\delta_3$, whose kernel on the Atkin--Lehner quotient is generated by $w_2$. The corresponding quadratic cover is
\[
K_z=K\bigl(\sqrt{-(27j+16)}\bigr)=K\bigl(\sqrt{-P(z)}\bigr)
\]
by~\cite[Thm.~3.10, Cor.~3.11, Thm.~3.17]{BG} and~\eqref{eq:axis-squareclass}. It is CM because $P(z)$ is totally positive.

At $j=0$, geometric tame inertia has order four and is represented by $\gamma=1+\mathbf i+\mathbf j$, up to inversion~\cite[Lemma~5.5 and the geometric calculation in the proof of Prop.~5.7]{Sun}. Choose the torsor point $x=(A,\iota,\lambda,\alpha)$ so that this subgroup acts through $\gamma$. If a specialized inertia element $g$ sends $x$ to its translate under $\gamma^r$, equality of fine moduli points identifies ${}^gA$ with the transported marked object. Composing with the normalizer quasi-isogeny, we obtain an intertwiner $\mu_g$ for which $q_g=\mu_g\circ g$ satisfies
\[
\alpha^{-1}q_g[3]\alpha=R_{\gamma^{-r}}
\]
by~\eqref{eq:marked-transition}. This equality holds on three-torsion, since $\gamma$ is a unit at three. Other $B$-linear intertwiners differ by rational scalars and give the same projective operator. The identification $T_3(A)\simeq\Lambda$ in Lemma~\ref{lem:normalized-lattice} lifts the frame. Any two lifts of the unit transition differ by an element of $3\Lambda\subset\mathfrak P$, and hence have the same residue in $\Lambda/\mathfrak P\simeq\F_9$.

On the chosen multiplicity lattice, a unit with residue $a$ acts with eigenvalues $a,a^3$. For $\bar\gamma=1+\mathbf i$, where $\mathbf i^2=2$ in $\F_9$, their ratio is
\[
\frac{1+\mathbf i}{(1+\mathbf i)^3}=\mathbf i,
\]
of order four. The inverse transition reverses the generator and has the same order. The normalizing factors from the polarization and the scalar cochain do not change this projective action. Since the local degree at $z=\infty$ is two, inertia there acts by the square of this rotation, a non-trivial involution whose invariant lines are the two residual eigenlines.

At $z=\pm1,\pm2$, ramification of $K_z/K$ detects the reflections interchanging the two lines.

At $v_0$, the equality $v_0(z)=-1$ gives contact of order two with $j=0$. By the Specialization Inertia Theorem~\cite[\S3]{KLN}, inertia acts by this involution, whose two eigenlines are distinct in characteristic three, so any invariant line is one of the two lines. Since $K_{v_0}=\Q_{q_0}$ and $P(z)/z^4$ is a square there, the local quadratic field is $\Q_{q_0}(\sqrt{-1})$, an unramified quadratic extension, so Frobenius interchanges the two lines. This proves local absolute irreducibility at $v_0$.

The second place\footnote{If $\sqrt3\in K$, a rational prime $q_0\equiv7\pmod{12}$ cannot split completely in $K$. The second place avoids the need for both $q_0\equiv3\pmod4$ and $q_0\equiv1\pmod3$.} gives irreducibility after adjoining $\zeta_3$: at $v_1$, odd valuation of $P(z)$ makes inertia interchange the two lines. Both inertia groups belong to $G_{K(\zeta_3)}$, since their residue characteristics are different from three. An invariant line for the restriction would be one of the two lines by the first inertia action and would be moved by the second. Thus $\bar r_3|_{G_{K(\zeta_3)}}$ is absolutely irreducible.

\end{proof}

\subsection{Modularity}\label{ss:modularity}
The residual representation is induced from a character of the CM quadratic field $K_z$. We lift this character to an algebraic Hecke character of infinity type $(1,0)$ along a CM type. Its theta series gives the required modular form of parallel weight two.

\begin{lemma}\label{lem:theta-lift}
There is a cuspidal Hilbert theta series of parallel weight two whose residual representation is $\bar r_3$.
\end{lemma}
\begin{proof}
Let $c$ be the non-trivial element of $\Gal(K_z/K)$. The two lines give characters $\bar\psi$ and $\bar\psi^c$ of $G_{K_z}$. By Lemma~\ref{lem:residual-representation} they are distinct and
\[
\bar r_3\simeq\operatorname{Ind}_{G_{K_z}}^{G_K}\bar\psi.
\]
Here $\bar\psi$ is the full residual character, including the scalar factor from $\beta$.

Choose a CM type $\Phi$ of $K_z$, consisting of one complex embedding from each conjugate pair. There is an algebraic Hecke character $\psi_0$ of type one at the embeddings in $\Phi$ and zero at their conjugates. For the construction, work in a normal CM field containing the images of $K_z$. For a unit $u$, every conjugate of the type norm $\prod_{\tau\in\Phi}\tau(u)$ has absolute value $|\Nm_{K_z/\Q}(u)|^{1/2}=1$. Kronecker's theorem shows that this norm is a root of unity. These roots belong to the chosen normal field and form a finite group. Choose an integer modulus so deep at one rational prime that a root in this group congruent to one modulo that modulus is one. Then every unit congruent to one modulo the modulus has type norm one. Hence the character $(a)\mapsto\prod_{\tau\in\Phi}\tau(a)$ is well-defined on principal ray ideals. The finite ray class quotient and divisibility of $\overline\Q^\times$ extend it to all ideals prime to the modulus; choosing roots for finitely many ray class representatives keeps its values in a number field.

Let $\psi_{0,3}$ be the associated three-adic Galois character, with arithmetic-Frobenius values equal to the ideal character away from its conductor and three, and let $\bar\psi_0$ be its reduction. The quotient $\bar\eta=\bar\psi/\bar\psi_0$ is a finite character of $G_{K_z}$ with values in $\overline\F_3^\times$. Its image has order prime to three, so the Teichm\"uller lift $\eta$ is a finite-order character of the whole group $G_{K_z}$. By class field theory it corresponds to a finite-order Hecke character. Thus
\[
\widetilde\psi=\psi_{0,3}\eta,\qquad
\overline{\widetilde\psi}=\bar\psi
\]
as characters of the whole group $G_{K_z}$, including inertia at every ramified place. Twisting has not changed the infinity type.

Automorphic induction~\cite[Ch.~III, \S6]{AC} of this algebraic Hecke character gives a Hilbert theta series of parallel weight two, with Galois representation $\operatorname{Ind}\widetilde\psi$. It is cuspidal: invariance under $c$ would imply $\bar\psi=\bar\psi^c$. Its residual representation is $\bar r_3$.
\end{proof}

\begin{proposition}\label{prop:modularity}
The representation $r_3$ is attached to a cuspidal Hilbert modular representation $\Pi$ of parallel weight two over $K$. Its local component $\Pi_{v_0}$ is supercuspidal.
\end{proposition}
\begin{proof}
The integral realization in Lemma~\ref{lem:normalized-lattice} puts $r_3$ in $\GL_2(\cO_{E_3})$.

By Lemma~\ref{lem:potential-good} and~\eqref{eq:descent}, $r_3$ is potentially Barsotti--Tate above three. After good reduction and trivializing the scalar correction, $V_3(A)$ is crystalline and has each Barsotti--Tate weight twice at each embedding. Since it is the sum of two copies of $r_3$, the constituent has each weight once. If the constituent were potentially ordinary, then after a finite extension over which $A$ has good reduction and the scalar correction is trivial, it would have a weight-zero crystalline character as a subquotient. This character is unramified; continuity makes its Frobenius eigenvalue a $3$-adic unit, so it has slope zero. It would give a slope-zero subquotient in the crystalline realization of $V_3(A)$, contrary to Lemma~\ref{lem:potential-good}. Thus $r_3$ is nowhere potentially ordinary above three.

We apply Gee's corrected modularity lifting theorem~\cite[Thm.~1.1(1)--(3)]{Gee}\footnote{The cited statement is Theorem~1.1 of the published erratum to~\cite{Gee06}, also numbered Theorem~4.1 in arXiv:math/0601515v2.} with $p=3$. The determinant is cyclotomic times finite order, $r_3$ is potentially Barsotti--Tate above three, and its residual restriction to $G_{K(\zeta_3)}$ is absolutely irreducible. Lemma~\ref{lem:theta-lift} provides the required modular lift of parallel weight two. The modular lift is assumed to be potentially ordinary wherever $r_3$ is; this condition is vacuous here. The theorem requires only residual congruence, with no equality of the characteristic-zero determinants. It gives the desired $\Pi$. Compatibility with $r_\ell$ gives a conductor bound independent of the theta series.

At $v_0$, inertia is finite and monodromy is zero by potential good reduction. A local Galois-invariant line would meet a stable lattice in a saturated rank-one submodule, giving a residual invariant line contrary to Lemma~\ref{lem:residual-representation}. Hence the Weil representation is absolutely irreducible. A power of Frobenius centralizes the finite inertia image and hence the whole Weil action, so it is scalar by Schur's lemma. In particular, Frobenius is semisimple. Local--global compatibility away from three, as stated by Skinner~\cite[Introduction, (1)]{Skinner}, identifies this irreducible parameter with that of $\Pi_{v_0}$, making the component supercuspidal. This compatibility statement has no finite discrete-series hypothesis; the supercuspidal component just obtained provides that hypothesis for Jacquet--Langlands when $d$ is even.
\end{proof}

\subsection{Conductors and Jacobians}\label{ss:conductor-jacobian}
At the odd contacts, tame inertia gives conductor exponent at most two. Bounded-degree extensions control the conductor at the fixed places.

\begin{lemma}\label{lem:conductor}
The Hilbert modular representation $\Pi$ of Proposition~\ref{prop:modularity} satisfies
\begin{equation}\label{eq:conductor}
\Nm\operatorname{cond}(\Pi)\ll D_z^2.
\end{equation}
\end{lemma}
\begin{proof}
Let $v\notin S_1$ be an odd contact. The surface $A$ has good reduction over $L_0$ above $v$, and $\beta^2=\chi$ is unramified there. For $g\in I_v\cap G_{L_0}$ the intertwiner is the identity, and good reduction makes the Tate-module action trivial, so only the scalar $\beta(g)^{-1}$ remains. For $\ell$ different from the residue characteristic,
\[
R_\ell(I_v\cap G_{L_0})=\beta^{-1}(I_v\cap G_{L_0})\subseteq\{\pm1\}.
\]
The index $[I_v:I_v\cap G_{L_0}]$ is at most two, so the image $R_\ell(I_v)$ has order at most four. Wild inertia is a pro-$p$ group with $p\ne2$, hence acts trivially. Thus the conductor exponent of the rank-two constituent is at most two. Away from $S_1$ and the odd contacts the representation is unramified.

At the fixed places away from three, $A$ has good reduction over $L_0$ by the argument in \S\ref{ss:tate-descent}. Equation~\eqref{eq:descent} makes $r_3$ unramified over $L'$. Above three, pass to $r_5$ and adjoin $A[5]$ to $L'$. The extra degree is at most $\#\GL_4(\F_5)$, and the same finite-inertia argument gives good reduction. Over this extension the scalar correction is already trivial. For a fixed $v$, the local field $K_v$ has only finitely many extensions of this bounded degree. Their ramification breaks, and hence the conductor exponents of the two-dimensional constituents, are uniformly bounded.

Compatibility in Proposition~\ref{prop:tate-descent}, together with Chebotarev and semisimplicity after modularity, identifies the semisimplifications of $r_\ell$ with the Galois representations of $\Pi$ for $\ell=3,5$. These representations are irreducible, so $r_\ell$ itself is irreducible and agrees with them. Local--global compatibility away from $\ell$~\cite[Introduction, (1)]{Skinner} identifies their Frobenius-semisimplified Weil--Deligne parameters with those of $\Pi$. Frobenius semisimplification preserves the monodromy operator and the Artin conductor, giving~\eqref{eq:conductor}.
\end{proof}

\begin{lemma}\label{lem:shimura-jacobian}
There is a Jacobian $J_U$, taken over the union of the components of a compact Shimura curve, such that
\[
\dim J_U\ll D_z^4,\qquad \htF(J_U)\ll D_z^{24},\qquad
\Hom_{L'}(A,J_U)\ne0.
\]
In particular, $J_U$ has an abelian subvariety $A'$ defined over $L'$ and isogenous to $A$.
\end{lemma}
\begin{proof}
\emph{Transfer.} By Proposition~\ref{prop:modularity}, $\Pi_{v_0}$ is supercuspidal. Jacquet--Langlands~\cite[Thm.~16.1]{JL} transfers $\Pi$ to the quaternion algebra over $K$ that is ramified at $d-1$ real places, at $v_0$ when $d$ is even, and nowhere else. The number of ramified places is even. Its Shimura curve is compact, since $d>1$.

\emph{The level.} Choose a fixed neat level $U_0$ contained in the product of local maximal compact subgroups. At a split finite place of conductor exponent $n$, the newvector theorem of Casselman~\cite[Thm.~1]{Casselman} gives a vector fixed by $K_1(\mathfrak v^n)$. For $n\ge1$, this subgroup stabilizes the row $(0,1)$ modulo $\mathfrak v^n$. Every primitive row extends to an invertible matrix, so, with $q=\Nm\mathfrak v$,
\[
[\GL_2(\cO_{K_v}):K_1(\mathfrak v^n)]
=q^{2n}-q^{2n-2}\le q^{2n}.
\]
For $n=0$ the index is one.

At the finite place where the quaternion algebra is ramified, if present, the bounded-degree extensions in the proof of Lemma~\ref{lem:conductor} leave only finitely many restrictions to inertia. By Clifford theory, the restriction of an irreducible Weil representation to inertia is multiplicity-free, since the quotient by inertia is cyclic. Its components form one Frobenius orbit, and extending one component to its Frobenius stabilizer is unique up to unramified twist. Thus there are finitely many Weil representations up to unramified twist. The local Langlands and Jacquet--Langlands correspondences give the same finiteness for the transferred local representations.

Choose a common open subgroup of the local maximal compact fixing a non-zero vector in a representative of each class; unramified twists are trivial on it. Intersect these subgroups with $U_0$ to obtain a neat level $U$ fixing a non-zero vector in the transferred representation. The index of the intersection is bounded by the product of the local indices, so~\eqref{eq:conductor} gives
\[
I=[U_0:U]\ll\bigl(\Nm\operatorname{cond}(\Pi)\bigr)^2\ll D_z^4.
\]
\emph{The Jacobian.} Let $X_U$ be the entire canonical Shimura curve at level $U$, and put $J_U=\operatorname{Pic}^0_{X_U/K}$. This abelian variety is defined over $K$; over $\overline K$ it is the product of the Jacobians of the geometric components, even if Galois permutes them. The connected components at level $U$ are finite \emph{\'etale} covers of the fixed components at neat level $U_0$. If their degrees are $n_i$, then $\sum_i n_i\ll I$. Neat compact components have genus at least two. Their genera are $O(n_i)$ by Riemann--Hurwitz, and their Belyi degrees are $O(n_i)$ by composition with fixed Belyi maps~\cite{Belyi}. The estimate of Javanpeykar~\cite[Thm.~1.1.1]{Jav}\footnote{The original and Deligne normalizations differ by a fixed multiple of the dimension. Converting between them contributes $O(\dim J_U)$ and does not change~\eqref{eq:jacbound}.}, namely $\htF(\operatorname{Jac} C)\le13\cdot10^6 g(C)\deg_B(C)^5$, yields
\begin{equation}\label{eq:jacbound}
\dim J_U\ll I\ll D_z^4,\qquad
\htF(J_U)\ll\sum_i n_i^6\ll I^6\ll D_z^{24}.
\end{equation}

\emph{The Galois constituent.} For parallel weight two and $w=2$, the coefficient sheaf in Saito~\cite[(2.2), Lemma~3.1(ii), (3.3) and (3.8)]{Saito} is constant, and his cohomological decomposition gives a two-dimensional $\Pi$-constituent $W$ of
\[
V_3(J_U)\otimes E_3\simeq
H^1_{\mathrm{\acute et}}(X_{U,\overline K},E_3)^\vee,
\]
after a further coefficient extension if necessary. To fix the convention, put $a_v=\operatorname{tr}r_3(\operatorname{Fr}^{\mathrm{ar}}_v)$. The Hecke polynomial on the $H^1$ constituent for geometric Frobenius is
\[
X^2-a_vX+(\Nm v)\chi^{-1}(\operatorname{Fr}^{\mathrm{ar}}_v).
\]
Dualizing $H^1$ and replacing geometric by arithmetic Frobenius leaves these eigenvalues unchanged, so this is also the arithmetic Frobenius polynomial of $W$. It agrees with that of $r_3$; Chebotarev and semisimplicity give $W\simeq r_3$, with no additional Tate or finite-order twist.

\emph{Homomorphisms.} Over $L'$, equation~\eqref{eq:descent} gives $V_3(A)\otimes_{\Q_3}E_3\simeq(r_3|_{G_{L'}})^{\oplus2}$. Since $W\simeq r_3$, we have
\[
\Hom_{G_{L'}}\bigl(V_3(A)\otimes_{\Q_3}E_3,\,
V_3(J_U)\otimes_{\Q_3}E_3\bigr)\ne0.
\]
Invariants in this finite-dimensional Hom space commute with the coefficient extension, so the Hom space is already non-zero over $\Q_3$. The homomorphism theorem of Faltings~\cite[\S5, Cor.~1 to Satz~4]{Faltings} gives $\Hom_{L'}(A,J_U)\ne0$. Its image $A'$ is a surface isogenous to $A$, since $A$ is geometrically simple.
\end{proof}

\subsection{Comparison of heights}\label{ss:height-comparison}
We compare $A$ with the surface factor of $J_U$, so the isogeny estimate is applied in dimension two.

\begin{lemma}\label{lem:surface-height}
The quaternionic surface $A$ satisfies $\htF(A)\ll D_z^{24}$.
\end{lemma}
\begin{proof}
Let $A'$ be the surface in Lemma~\ref{lem:shimura-jacobian}. By R\'emond~\cite[Cor.~1.2 and the remark after Cor.~1.3]{Remond}, stable Faltings heights satisfy
\[
\htF(A')+\htF(J_U/A')\le\htF(J_U).
\]
Together with~\eqref{eq:jacbound} and Bost's lower bound linear in dimension, as recalled by Pazuki~\cite[Rem.~1.4]{Pazuki}, this implies
\[
\htF(A')\le\htF(J_U)+O(\dim J_U)\ll D_z^{24}.
\]
Since $\dim A'=2$ and $[L':\Q]$ is uniformly bounded, the isogeny height comparison~\cite[(7.13)]{vKK23}, starting from $A'$, whose height is bounded, gives
\[
|\htF(A)-\htF(A')|\ll\log\max\{2,\htF(A')\};
\]
see also~\cite[Thm.~1.4]{GR}. Hence $\htF(A)\ll D_z^{24}$.
\end{proof}

\begin{lemma}\label{lem:quotient-height}
On the fixed quaternionic family, the height of the moduli coordinate satisfies
\[
h(j)\ll1+\max\{0,\htF(A)\}.
\]
\end{lemma}
\begin{proof}
Pass to a fixed fine cover $X_\theta$ of the original quaternionic moduli curve by adding an even theta level to the marked polarized fibres. Choose the level sufficiently large that the theta-null coordinates determine the underlying principally polarized surface. Let $h_\theta$ be the theta height, which differs by $O(1)$ from the projective height of the theta-null point. The theta-null map is non-constant on each component: the quaternionic period map varies with the point of the upper half-plane. Hence the pullback of the hyperplane bundle has positive degree. Comparing heights of positive-degree line bundles on this fixed projective curve gives
\[
h(j)\ll1+h_\theta.
\]
Here $j$ is pulled back to $X_\theta$; the constants are independent of the field over which a lift of the fibre is chosen.

By the comparison of theta and stable Faltings heights~\cite[Cor.~1.3(1)]{Pazuki}, with dimension and theta level fixed,
\[
\left|h_\theta-\tfrac12\htF(A)\right|
\ll\log\bigl(\max\{1,h_\theta\}+2\bigr).
\]
Absorbing the logarithmic term gives $h_\theta\ll1+\max\{0,\htF(A)\}$ and hence the assertion. Changing between the finitely many Atkin--Lehner lifts alters the Faltings height by a bounded amount, since the corresponding isogenies have bounded degree, as in~\cite[proof of Prop.~3.1]{BB}.
\end{proof}

\begin{proof}[Proof of Proposition~\ref{prop:height}]
The CM parameters have already been included in the constant. For the remaining parameters, Lemmas~\ref{lem:surface-height} and~\ref{lem:quotient-height} give $h(j)\ll D_z^{24}$. The rational map~\eqref{eq:shimura-map} has degree six, so $h(j)=6h(z)+O(1)$. By Lemma~\ref{lem:five-marks},
\[
h(T)\ll D_\Theta(T)^{24}.
\]
This proves the proposition with $\kappa=24$.
\end{proof}

\section{Congruences on an elliptic curve}\label{sec:square}
We now assume the height hypothesis~\eqref{eq:height} and construct the Diophantine relations of Proposition~\ref{prop:square} from local congruences on a rank-one $\cO$-module of points on an elliptic curve. Their divisibility and height properties give a definition of squaring in \S\ref{ss:index-arithmetic}.

\begin{proposition}\label{prop:square}
Let $K$ satisfy the height estimate~\eqref{eq:height}. There are a finite extension $M/K$ containing $\zeta_3$, a curve $E:y^2=x^3+a^2$ with $a\in M^\times$, and a free rank-one $\cO$-module $\Gamma=\cO P_0\subset E(M)$ Diophantine over $K$. For each fixed $t\ge1$ there is a Diophantine relation $\mathcal T_t\subset\Gamma^2\times K^t$ with the following properties. Write $P_j=[n_j]P_0$ and $\Delta=n_1^2-n_2$.
\begin{enumerate}
\item For each $\mathbf b=(b_1,\ldots,b_t)\in K^t$ there is an integer $N_{\mathbf b}>0$ such that $\Delta\in N_{\mathbf b}\cO$ implies $(P_1,P_2,\mathbf b)\in\mathcal T_t$.
\item If $(P_1,P_2,\mathbf b)\in\mathcal T_t$ and $\Delta\ne0$, then $\max_i h(b_i)\ll\sqrt{|\Delta|}$, uniformly in the pair and in $\mathbf b$.
\end{enumerate}
Write $\mathcal T=\mathcal T_1$.
\end{proposition}

\begin{lemma}\label{lem:height-exponent}
Let $K$ be any number field. Suppose the height estimate~\eqref{eq:height} holds for some admissibility data and exponent $\kappa>0$. For any $\eta>0$, one can choose a set $\Theta'$ of even cardinality, formed as a disjoint union of integer translates of $\Theta$, and strengthen the pole conditions so that
\[
1+h(T)\ll D_{\Theta'}(T)^\eta
\]
for all parameters admissible for the new data.
\end{lemma}
\begin{proof}
Take an even integer $r\ge\kappa/\eta$ and an integer $t_0>0$ such that the translates $\Theta-it_0$ ($0\le i<r$) are disjoint. Mark their union $\Theta'$, enlarge $S_0$ to $S_0'$ so that the new marks are integral and have distinct reductions outside $S_0'$, and prescribe a pole at each place of $S_0'$ deeper than all the marks, preserving the old pole requirements. Each $T+it_0$ is then admissible for the old data and has height $h(T)+O(1)$. The contact sets are disjoint and
\[
D_{\Theta'}(T)=\prod_{i<r}D_\Theta(T+it_0).
\]
The prescribed poles rule out old contacts at the places of $S_0'\setminus S_0$. Choose $i$ for which $D_\Theta(T+it_0)$ is smallest. Then
\[
1+h(T)\ll D_\Theta(T+it_0)^\kappa
\le D_{\Theta'}(T)^{\kappa/r}\le D_{\Theta'}(T)^\eta.\qedhere
\]
\end{proof}

From now on in this section, $K$ is a number field satisfying~\eqref{eq:height}, and $d=[K:\Q]$. After enlarging the set of marks and strengthening the pole conditions as in Lemma~\ref{lem:height-exponent}, we may assume that $|\Theta|$ is even and $\kappa\le1/(4d)$. Put
\begin{equation}\label{eq:contact-polynomial}
R(T)=\prod_{\theta\in\Theta}(T-\theta).
\end{equation}
To prove Proposition~\ref{prop:square}, we test the local congruences at the contact primes of $s,s+b_1,\ldots,s+b_t$ and bound $h(b_i)$ by taking differences. The divisibility assertion in Proposition~\ref{prop:square}(1) provides witnesses for the integer-recovery argument in \S\ref{ss:embedded-integers}.

On $\cO$ we take the complex absolute value, so $\Nm_{\Q(\zeta_3)/\Q}(c)=|c|^2$.

\subsection{A rank-one module on an elliptic curve}\label{ss:cm-module}
Let $M$ be the field obtained from $K(\zeta_3)$ by adjoining the square root of a rational prime unramified in $K(\zeta_3)$. It is Galois over $K$ and quadratic over $K(\zeta_3)$; let $\sigma$ be the non-trivial automorphism of $M/K(\zeta_3)$. Let $L$ be the compositum of $HM$ and the narrow Hilbert class field of $K$. Choose a rational prime $p_* >3$ split completely in the normal closure of $L/\Q$, and fix a place $w_*\mid p_*$ of $M$.

\begin{lemma}\label{lem:rankone}
There is an $a\in\cO_M$ such that, for $E_a:y^2=x^3+a^2$, the module $E_a(M)/E_a(M)_{\tors}$ is free of rank one over $\cO$, with
\[
w_*(a)\equiv1,\qquad w_*(\sigma(a))\equiv0\pmod3.
\]
\end{lemma}

We construct $a$ in \S\ref{app:rank}. For $\lambda=1-\zeta_3$, cubic twisting reduces the $\lambda$-Selmer group of an initial twist to the one-dimensional subspace coming from torsion. A final twist by a triple of primes from~\cite[Prop.~3.1]{ABHS} has an explicit point and Selmer dimension two. Since the torsion quotient has dimension one, the free $\cO$-rank is one. In particular, $E_a(M)$ has Mordell--Weil rank two over $\Z$. Since $p_*$ splits in $M$, it is congruent to one modulo three, and $w_*$ and $\sigma^{-1}w_*$ are distinct. The valuation conditions ensure that $\sigma(a)/a$ is a non-cube in $M$, as required in Lemma~\ref{lem:prime-constellations}.

We represent points by their affine coordinates in a fixed $K$-basis of $M$, together with a separate value $0_E$ for the identity. The curve, its group law and the action of $\Gal(M/K)$ are then given by finite systems over $K$. Let $e_{\tors}$ be the torsion exponent of $E_a(M)$ and put $\Gamma=e_{\tors}E_a(M)$. As the image of multiplication by $e_{\tors}$, the group $\Gamma$ is Diophantine over $K$. It is torsion-free, and hence free of rank one over the principal ideal domain $\cO$. Fix a generator $P_0$.

For $P=[n]P_0\in\Gamma$, we call $n\in\cO$ its \emph{index}, and put $\Gamma_{\Z}=\{[n]P_0:n\in\Z\}$.

Conjugation by $\sigma$ gives an index-preserving bijection from $\Gamma$ to its conjugate on $E_{\sigma(a)}$, because $\sigma$ fixes $\zeta_3$.

Put $\rho=1/x$ and let $Z=-x/y$ be the formal parameter at the identity, with $\rho(0_E)=Z(0_E)=0$. Their poles away from the identity are points of order three and two, respectively, so both functions are defined on the torsion-free group $\Gamma$.

\subsection{Local congruences}\label{ss:local-congruences}
We begin with the identity underlying the local congruences. Suppose that $w\nmid6a\sigma(a)$ and that the reductions of $E_a$ and $E_{\sigma(a)}$ at $w$ are non-trivial cubic twists. After identifying them over the algebraic closure of the residue field, their Frobenius endomorphisms take the form $\pi$ and $\xi\pi$, with $\xi$ a non-trivial cube root of unity. In the identity
\[
(1-\xi)(1-\pi)+(1-\xi^{-1})(1-\xi\pi)=3
\qquad(\xi^2+\xi+1=0),
\]
the two summands annihilate the respective groups of points over that field. Thus $[3]P$ decomposes into points in the two reduction kernels, even when the two group orders have a common factor.

Fix a place $w\nmid6a\sigma(a)$, so the equations for $E_a$ and $E_{\sigma(a)}$ are smooth modulo $w$. The action $[\zeta_3](x,y)=(\zeta_3x,y)$ shows that $[c]$ acts on the tangent space by $c$. Thus, if $U\ne0_E$ reduces to the identity,
\begin{equation}\label{eq:tangent}
\frac{Z([c]U)}{Z(U)}\equiv c\pmod{\mathfrak m_w}\qquad(c\in\cO),
\end{equation}
where $\mathfrak m_w$ is the maximal ideal of $\cO_{M,w}$. Put $\delta=\sigma(a)/a$. Write $P_j=[n_j]P_0$ for $j=0,1,2$, with $n_0=1$, and put $\Delta=n_1^2-n_2$.

\begin{samepage}
\begin{definition}[The local congruences]\label{def:local-congruences}
We say that $(P_1,P_2)$ satisfies the local congruences at $w$ if there are decompositions
\[
[3]P_j=U_j+V_j\qquad(j=0,1,2)
\]
in $\Gamma$, with $U_0,V_0\ne0_E$, for which $U_j$ and $V_j^\sigma$ reduce to the identity and, on putting
\[
B_j=\frac{Z(U_j)}{Z(U_0)},\qquad C_j=\frac{Z(V_j^\sigma)}{Z(V_0^\sigma)}\qquad(j=1,2),
\]
we have
\begin{equation}\label{eq:local-congruences}
B_j-C_j\in\mathfrak m_w\quad(j=1,2),\qquad B_1^2-B_2\in\mathfrak m_w.
\end{equation}
\end{definition}
\end{samepage}

Reduction to the identity is expressed by $w(\rho)>0$, with $w(0)=+\infty$.

\begin{lemma}\label{lem:local-congruences}
Let $w\nmid6a\sigma(a)$.
\begin{enumerate}
\item If the local congruences hold at $w$, then $B_j,C_j$ are integral, $B_j\equiv C_j\equiv n_j\pmod{\mathfrak m_w}$, and $\Delta\in\mathfrak m_w$.
\item If $\delta$ is a non-cube in the residue field at $w$, then the local congruences hold whenever $\Delta\in\mathfrak m_w$.
\end{enumerate}
\end{lemma}
\begin{proof}
Suppose first that the local congruences hold. Write $U_j=[c_j]P_0$, $V_j=[d_j]P_0$. Then $c_j+d_j=3n_j$, with $n_0=1$. In the identity $[c_0]U_j=[c_j]U_0$, factor the formal series as $Z([c_0]U_j)=Z(U_j)(c_0+O(Z(U_j)))$. Dividing by $Z(U_0)$ gives
\[
(c_0+e_j)B_j=c_j+e_j',\qquad e_j,e_j'\in\mathfrak m_w,
\]
without assuming that $B_j$ is integral. The conjugate identity gives
\[
(d_0+f_j)C_j=d_j+f_j',\qquad f_j,f_j'\in\mathfrak m_w,
\]
where $\sigma$ again fixes the CM coefficients. Since $B_j-C_j\in\mathfrak m_w$ by~\eqref{eq:local-congruences}, adding gives
\[
(3+\eta_j)B_j=3n_j+\eta_j',\qquad\eta_j,\eta_j'\in\mathfrak m_w.
\]
The coefficients $c_0,d_0$ lie in $\cO$, and hence are $w$-integral. As $w\nmid3$, the coefficient of $B_j$ is a unit. In particular $B_j$ and $C_j$ are integral, $B_j\equiv n_j\pmod{\mathfrak m_w}$, and the square congruence gives $\Delta\equiv0\pmod w$.

For (2), write $k_w=\F_q$. Since $\zeta_3\in\F_q$, the $q$-power Frobenius endomorphism of $\widetilde E_a$ commutes with $[\zeta_3]$. The field $\Q(\zeta_3)$ is its own centralizer in $\End(\widetilde E_{a,\overline{\F}_q})\otimes\Q$, which is $\Q(\zeta_3)$ or a definite quaternion algebra. So Frobenius lies in $\Q(\zeta_3)$, and, being integral, in its maximal order $\cO$. Denote it by $\pi$; its norm is $q$.

Choose $\alpha$ with $\alpha^3=\delta$. The $\cO$-linear isomorphism from the second reduction to the first sends $(x,y)$ to $(x/\alpha^2,y/\alpha^3)$. It conjugates the second Frobenius to $\xi\pi$, where $\xi=\alpha^{2(q-1)}=\delta^{2(q-1)/3}$ is a non-trivial cube root of unity because $\delta$ is a non-cube. Put
\begin{equation}\label{eq:annihilators}
c=(1-\xi)(1-\pi),\qquad d'=(1-\xi^{-1})(1-\xi\pi),\qquad c+d'=3.
\end{equation}
The factor $1-\pi$ kills the points on the first reduction over $\F_q$, and $1-\xi\pi$ kills those on the second. Take $U_j=[c]P_j$ and $V_j=[d']P_j$. The endomorphisms $1-\pi$ and $1-\xi\pi$ are non-zero because Frobenius has norm $q>1$. Thus both denominators are non-zero, and the two ratios reduce to $n_j$ by~\eqref{eq:tangent}. Equation~\eqref{eq:local-congruences} now holds whenever $\Delta\equiv0\pmod w$.
\end{proof}

\begin{example}\label{ex:cubic-twists}
Over $\F_7$ take $a=1$, $\delta=2$ and $\zeta_3\mapsto2$. The two curves have $12$ and $3$ points. With $\pi=-3-2\zeta_3$ and $\xi=\zeta_3$, formula~\eqref{eq:annihilators} gives $c=6$ and $d'=-3$. These annihilate the respective groups and sum to three, even though the two group orders have a common factor.
\end{example}

\subsection{Prime constellations}\label{ss:contact-parameters}
For the splitting condition, fix a primitive element of $H/K$ integral over $\cO_K$, with monic minimal polynomial $f\in\cO_K[Y]$. Let $S$ be the finite set of rational primes lying below a prime divisor of the discriminant of $f$, below $S_0$, or below the fixed set $S_c$ for $M$ in Lemma~\ref{lem:odd}, together with those ramifying in $M$ or dividing $\Nm_{M/\Q}(6a\sigma(a))$. Retain the original pole bounds and, at each place above $S$, require a pole deeper than every mark. These additional conditions only restrict the admissible parameters and exclude contacts above $S$, so the height estimate~\eqref{eq:height} remains applicable. For the polynomial~\eqref{eq:contact-polynomial}, a pole gives the even valuation $v(R(T))=|\Theta|v(T)$, so the places at which $R(T)$ has odd valuation are the contact primes, all unramified in $M$.

Relative upper density is measured in boxes for a fixed integral basis $(\omega_i)$ of $K$: it is the limsup, as $X\to\infty$, of the proportion of all prime elements $\sum_i n_i\omega_i$ with $|n_i|\le X$ that belong to the given set; see~\cite[\S1 and Def.~2.2]{Kai}.

\begin{lemma}\label{lem:prime-constellations}
There is a set $\mathcal P$ of totally positive prime elements of $\cO_K$, of positive relative upper density, with the following properties. The prime ideal generated by any element of $\mathcal P$ splits completely in $HM$ and admits a place $w$ of $M$ above it at which $w\nmid6a\sigma(a)$ and $\delta$ is a non-cube. For any finite $\cB\subset\cO_K$, there are $\alpha\in\cO_K$ and a positive integer $k$ such that the elements of $\alpha+k\cB$ belong to $\mathcal P$ and are pairwise non-associate. The same holds after removing from $\mathcal P$ the generators of finitely many prime ideals.
\end{lemma}
\begin{proof}
Since $w_*(\delta)\equiv-1\pmod3$, the cubic Kummer extension $M(\sqrt[3]{\delta})/M$ ramifies at $w_*$ while $L/M$ is unramified there. In a common Galois closure over $K$, choose an element fixing $L$ and moving $\sqrt[3]{\delta}$. Its Chebotarev primes split in $HM$, have totally positive generators, and admit a place above them where $\delta$ is a non-cube. Passing to the conjugacy class can change the chosen place of $M$, but preserves the existence of such a place. Chebotarev gives $\gg Y/\log Y$ such prime ideals of norm at most $Y$. Discard the finitely many primes of bad reduction or dividing $6a\sigma(a)$.

Choose a totally positive generator $\varpi$ for each selected prime ideal and adjust it by a totally positive unit as follows. The vector $(\log|\tau(\varpi)|)_\tau$ has one coordinate for each real embedding or complex pair, with weights one and two respectively. After subtracting $(\log\Nm v)/d$ from every coordinate, the weighted sum of the coordinates is zero. The logarithms of totally positive units form a full lattice there; moving into a fixed bounded fundamental region bounds every conjugate by $O_K((\Nm v)^{1/d})$, with the same bound for its coordinates in the fixed integral basis. This gives $\gg X^d/\log X$ such generators in a box of side $O_K(X)$. The upper bound for all prime elements in~\cite[Prop.~8.17]{Kai} proves positive relative upper density, which is unchanged if finitely many prime ideals are removed. The constellation theorem~\cite[Thm.~1.4]{Kai} now places a copy $\alpha+k\cB$ of any finite set $\cB\subset\cO_K$ among these generators, with $k$ a positive integer and the elements pairwise non-associate.
\end{proof}

A contact is called \emph{simple} if its contact order is one.

\begin{lemma}\label{lem:contact-parameters}
For any finite set $U\subset K$ containing zero, there is an $s\in K$ such that all $s+u$, $u\in U$, are totally positive, satisfy the prescribed pole conditions, and each has at most $|\Theta|$ contact primes. Every contact is simple, and its prime ideal is generated by an element of the set $\mathcal P$ of Lemma~\ref{lem:prime-constellations}.
\end{lemma}
\begin{proof}
Choose a positive integer $D$ clearing the denominators of $U$ and the marks, with valuation at each place above $S$ exceeding the prescribed pole depths and the pole orders of their elements. Take $\cB=\{D(u-\theta):u\in U,\ \theta\in\Theta\}$, with repetitions removed. Discard primes above $S$ and those dividing $D$. By Lemma~\ref{lem:prime-constellations}, choose $\alpha,k$. Put $s=\alpha/(Dk)$. Then
\[
s+u-\theta=\frac{\alpha+kD(u-\theta)}{Dk}.
\]
Each numerator is a chosen prime element, coprime to $k$: otherwise a prime dividing $k$ and one numerator would divide every numerator, which are pairwise non-associate. There are at least two numerators because the enlarged set of marks has at least two elements. These expressions have the prescribed poles and at most $|\Theta|$ contacts for each $s+u$, all simple. Since $0\in\Theta$, all these translates are totally positive. The poles at any new denominator primes contribute even valuations to $R(T)$.
\end{proof}

\subsection{Congruences at the contact primes}\label{ss:global-condition}
The following lemma expresses a congruence simultaneously at all odd valuations outside a fixed finite set. Its proof is in \S\ref{app:odd}.

\begin{lemma}\label{lem:odd}
Fix a number field $k$ and the dimensions of an array. There is a finite set $S_c$ of finite places, depending only on $k$, such that the following condition on $g\in k^\times$ and the entries $t_{ij}\in k$ is Diophantine: for each $v\notin S_c$ with $v(g)$ odd, some row has all its entries in $\mathfrak m_v$.
\end{lemma}

We say that a row \emph{vanishes modulo $v$} if all its entries lie in $\mathfrak m_v$; the row may depend on $v$. The array includes all Galois-conjugate rows, so it suffices for an original row to vanish modulo one place of $M$ above each contact prime of $K$. In our application over $M$, the prescribed poles make $R(T)$ have even valuation at $S_c$, so its odd valuations all occur outside the exceptional set. The pole conditions are Diophantine through fixed valuation rings~\cite[\S3, pp.~203--204]{Rumely}, and total positivity through non-zero sums of four squares~\cite{Siegel}. We omit positivity when $K$ has no real places.

\begin{definition}[The global condition]\label{def:global-condition}
For $P_1,P_2\in\Gamma$ and $T\in K$, let $\mathcal C(P_1,P_2;T)$ hold if $T\notin\Theta$ satisfies the fixed pole conditions and is positive at every real place, and there exist $y\in K$ and decompositions
\[
[3]P_j=U_{ij}+V_{ij},\qquad U_{i0},V_{i0}\ne0_E
\quad(1\le i\le|\Theta|,\ 0\le j\le2),
\]
where $P_0$ is the fixed generator and all $U_{ij},V_{ij}$ belong to $\Gamma$, with the following property. Put
\[
B_{ij}=\frac{Z(U_{ij})}{Z(U_{i0})},\qquad
C_{ij}=\frac{Z(V_{ij}^\sigma)}{Z(V_{i0}^\sigma)}\qquad(j=1,2).
\]
The rows below and all their $\Gal(M/K)$-conjugates satisfy the condition of Lemma~\ref{lem:odd} over $M$, with $g=R(T)$:
\[
\begin{split}
\bigl(&\rho(U_{i0}),\rho(U_{i1}),\rho(U_{i2}),
\rho(V_{i0}^\sigma),\rho(V_{i1}^\sigma),\rho(V_{i2}^\sigma),\\
&B_{i1}-C_{i1},B_{i2}-C_{i2},B_{i1}^2-B_{i2},f(y)\bigr).
\end{split}
\]

\end{definition}

\begin{definition}[The relations $\mathcal T_t$]\label{def:square-relation}
For $t\ge1$, the relation $\mathcal T_t\subseteq\Gamma^2\times K^t$ consists of the tuples $(P_1,P_2,b_1,\ldots,b_t)$ for which there exists $s\in K$ such that $\mathcal C(P_1,P_2;s)$ and $\mathcal C(P_1,P_2;s+b_i)$ hold for $1\le i\le t$. Put $\mathcal T=\mathcal T_1$.
\end{definition}

\begin{proposition}\label{prop:global-congruences}
The relation $\mathcal C(P_1,P_2;T)$ is Diophantine over $K$. If it holds, then $T$ is admissible; moreover, if $\Delta\ne0$, the residue characteristic of every contact prime divides $\Nm_{\Q(\zeta_3)/\Q}(\Delta)$. For any finite $U\subset K$ containing zero, there is an $s\in K$ with the following property. Let $N_U$ be the product of the distinct residue characteristics at the contacts of all $s+u$, $u\in U$. Then, for any $P_1,P_2\in\Gamma$, the condition $\Delta\in N_U\cO$ implies $\mathcal C(P_1,P_2;s+u)$ for every $u\in U$.
\end{proposition}
\begin{proof}
The relation is Diophantine by Lemma~\ref{lem:odd} and the preceding local descriptions.

Suppose $\mathcal C(P_1,P_2;T)$ holds. Let $v$ be a contact prime and choose a place $w$ of $M$ above it. Since $v$ lies outside $S$, the extension is unramified there and $w(R(T))$ is odd. By Lemma~\ref{lem:odd}, some row vanishes modulo $w$. If this is the $\tau$-conjugate of an original row, with $\tau\in\Gal(M/K)$, testing it at $w$ is equivalent to testing the original row at $\tau^{-1}w$. Lemma~\ref{lem:local-congruences}(1) there gives $\Delta\in\mathfrak m_{\tau^{-1}w}$. The same row shows that $f(y)\in\mathfrak m_w$. Since $y\in K$ and $f$ is monic, $y$ is integral at $v$ and $f$ has a root modulo $v$. The extension $H/K$ is Galois and $v$ avoids the discriminant of $f$, so Frobenius is the identity. Thus $v$ splits in $H$, and its residue characteristic divides the norm of $\Delta$ when $\Delta\ne0$.

To construct witnesses, choose all $s+u$, $u\in U$, by Lemma~\ref{lem:contact-parameters}, and let $N_U$ be the product of the distinct residue characteristics at their contacts. If $\Delta\in N_U\cO$, Lemma~\ref{lem:local-congruences}(2) provides one row at a suitable place above each contact. Its conjugates vanish modulo all places above that contact. At most $|\Theta|$ rows are needed for each parameter; unused rows may repeat one of these, or the fixed decomposition $[3]P_j=P_j+[2]P_j$. The denominators for $j=0$ are non-zero. By weak approximation, we choose a single $y\in K$ such that $f(y)$ vanishes modulo all contact primes of the $s+u$. This constructs the witnesses for each parameter in the list.
\end{proof}

\begin{proof}[Proof of Proposition~\ref{prop:square}]
The relations $\mathcal T_t$ of Definition~\ref{def:square-relation} are Diophantine by Proposition~\ref{prop:global-congruences}, which also proves the first assertion. For the second assertion, suppose $\Delta\ne0$. The contact primes of each parameter $T=s,s+b_1,\ldots,s+b_t$ satisfying $\mathcal C(P_1,P_2;T)$ lie above divisors of $|\Nm_{\Q(\zeta_3)/\Q}(\Delta)|=|\Delta|^2$. The product of the residue-field sizes of the primes of $K$ over $p$ is at most $p^d$. Hence
\[
D_\Theta(T)\le|\Delta|^{2d},\qquad h(T)\ll|\Delta|^{2d\kappa}\le\sqrt{|\Delta|}.
\]
Taking differences gives $h(b_i)\le h(s)+h(s+b_i)+\log2\ll\sqrt{|\Delta|}$ for all $i$.
\end{proof}

\section{The integers in \texorpdfstring{$K$}{K}}\label{sec:integers}
Throughout this section, $K$ is a number field satisfying the height hypothesis, and we fix the data $M,E,\Gamma,P_0,\mathcal T_t$ of Proposition~\ref{prop:square}. We define arithmetic on the indices in Proposition~\ref{prop:index-arithmetic} and identify the integer indices with elements of $K$ in Proposition~\ref{prop:integer-recovery}. This proves Theorem~\ref{thm:criterion} and leads to Corollaries~\ref{cor:main} and~\ref{cor:algebras}.

\subsection{Arithmetic on the elliptic curve}\label{ss:index-arithmetic}
For $P_j=[n_j]P_0$ and a positive integer $k$, let $\mathcal B_k(P_1,P_2)$ be the list of $K$-coordinates of $\rho([k]P_1)$ and $\rho([k]P_2)$ in the fixed basis of $M/K$.

\begin{proposition}\label{prop:index-arithmetic}
The map $n\mapsto[n]P_0$ gives a Diophantine model of $\cO$ on $\Gamma$. More precisely, for a sufficiently large fixed positive integer $k$,
\begin{equation}\label{eq:squaring-condition}
n_2=n_1^2\quad\Longleftrightarrow\quad
(P_1,P_2,\mathcal B_k(P_1,P_2))\in\mathcal T_t,\qquad t=2[M:K].
\end{equation}
\end{proposition}
\begin{proof}
If $n_2=n_1^2$, Proposition~\ref{prop:square}(1) supplies a common shift for the entire list. Conversely, suppose the right side of~\eqref{eq:squaring-condition} holds and put $\Delta=n_1^2-n_2$. If $\Delta\ne0$, set $X=\max(|n_1|,|n_2|)\ge1$. Since $|\Delta|\le2X^2$, Proposition~\ref{prop:square}(2) bounds the height of each coordinate in $\mathcal B_k(P_1,P_2)$ by $O(X)$. Since the basis of $M/K$ is fixed, $h(\sum_i b_i\omega_i)\le\sum_i h(b_i)+O(1)$. Thus both values of $\rho$ have height at most $CX$, with $C$ independent of $k$. Recall that $h(x(P))=2\hh(P)+O_E(1)$ and $\hh([c]P)=|c|^2\hh(P)$. Choose $j$ with $|n_j|=X$. Then $P_j\ne0_E$, and inversion preserves height, so
\[
h\bigl(\rho([k]P_j)\bigr)=2k^2X^2\hh(P_0)+O_E(1),
\]
where the error is uniform in $k$.
Since $\hh(P_0)>0$ and $X\ge1$, this contradicts the upper bound $CX$ once $k$ is chosen so that $2k^2\hh(P_0)$ exceeds the fixed upper-bound and error constants. Hence $\Delta=0$. This proves~\eqref{eq:squaring-condition}. Multiplication by this fixed $k$ involves only the group law. We have defined squaring on the indices, and $(u+v)^2-u^2-v^2=2uv$ gives multiplication; multiplication by two is injective on $\Gamma$. With $0_E$ and $P_0$ representing zero and one, these operations define a Diophantine copy of the ring $\cO$ on $\Gamma$.
\end{proof}

\subsection{The integer represented by an index}\label{ss:embedded-integers}
The set $\Z$ is Diophantine in $\cO$ by Denef~\cite{Den75}, so $\Gamma_{\Z}=\{[n]P_0:n\in\Z\}$ is now Diophantine in $\Gamma$. We may therefore quantify over integer indices. To recover the integer represented by an index, we compare a global height bound with increasingly close approximation at one finite place.

\begin{proposition}\label{prop:integer-recovery}
There is a Diophantine relation $\mathcal I\subseteq K\times\Gamma_{\Z}$ such that, for $b\in K$ and $n\in\Z$,
\[
(b,[n]P_0)\in\mathcal I\quad\Longleftrightarrow\quad b=n.
\]
\end{proposition}
\begin{proof}
Fix a place $w\mid p$ away from $6a$ and a non-zero integer multiple $W$ of $P_0$ reducing to the identity there; for instance, take $W=[\#\widetilde E(k_w)]P_0$. For $b\in K$ and $n\in\Z$, define $(b,[n]P_0)\in\mathcal I$ by requiring an integer $m\ge\max(m_0,|n|)$ such that $(0_E,[m]P_0,b)\in\mathcal T$ and
\begin{equation}\label{eq:recover}
V=[p^m]W,\qquad U=[n]V,\qquad Z(U)\equiv bZ(V)\pmod{Z(V)^2\cO_{M,w}}.
\end{equation}
Here $m_0\ge1$ will be fixed below. Proposition~\ref{prop:square}(2), applied with $\Delta=-m$, gives $h(b)\ll\sqrt m$, and Proposition~\ref{prop:square}(1) gives the $\mathcal T$-condition whenever $m$ is a positive multiple of $N_b$.

Put $t=Z(V)$. The formal-group expansion gives $Z(U)-nt\in t^2\cO_{M,w}$ for every $n\in\Z$. Each application of $[p](t)=pt+O(t^2)$ raises a positive valuation by at least one, so $w(t)\ge m$. Also $t\ne0$, since $V$ is a non-zero point of the torsion-free group $\Gamma$ and the zeros of $Z$ away from the identity are points of order three. Thus $b=n$ gives witnesses for arbitrarily large positive multiples of $N_b$. Conversely, the congruence in~\eqref{eq:recover} implies $w(b-n)\ge m$. If $b\ne n$, the product formula gives
\[
m\log \Nm w\le [M:\Q]h(b-n)
\le [M:\Q]\bigl(h(b)+\log(1+m)+\log2\bigr)
\ll\sqrt m+\log(1+m).
\]
The implied constant is independent of $b,n,m$, so this is impossible for all $m\ge m_0$ once $m_0$ is large enough.

The relation $e=p^m$ for $m\ge0$ is recursively enumerable and hence Diophantine on integer indices by DPRM~\cite{DPR,Mat}. Multiplication of indices expresses $V=[e]W$ and $U=[n]V$. We express the inequalities on $m,n$ by sums of four squares; Rumely~\cite[\S3, pp.~203--204]{Rumely} gives a Diophantine definition of the fixed valuation ring. This defines the required relation over $K$.
\end{proof}

\begin{proof}[Proof of Theorem~\ref{thm:criterion}]
Under the height hypothesis, Propositions~\ref{prop:square}, \ref{prop:index-arithmetic} and~\ref{prop:integer-recovery} show that the set of first coordinates of $\mathcal I$ is $\Z$ and is Diophantine over $K$.
\end{proof}

\begin{proof}[Proof of Theorem~\ref{thm:main} for totally real fields]
For totally real $K$ of degree greater than one, Proposition~\ref{prop:height} and Theorem~\ref{thm:criterion} apply. For $K=\Q$, apply this to $\Q(\sqrt2)$: keeping the free variable rational and writing the witnesses and equations in the basis $1,\sqrt2$ gives a Diophantine definition of $\Z$ over $\Q$.
\end{proof}

The proof for an arbitrary number field is completed in \S\ref{sec:consequences}.

\subsection{Recursively enumerable sets}\label{ss:other-consequences}
\begin{proof}[Proof of Corollary~\ref{cor:main}(1)]
Fix a $\Q$-basis $\omega_1,\ldots,\omega_d$ of $K$. Encode an element of $K$ as $q^{-1}\sum_i a_i\omega_i$, with $a_i,q\in\Z$ and $q>0$. The encoding permits duplicate representations. For a recursively enumerable subset $S\subseteq K^r$, its pullback to these integer tuples is still recursively enumerable, hence Diophantine over $\Z$ by DPRM. Theorem~\ref{thm:main} then restricts these variables to $\Z$ inside $K$, and the coordinate equations recover $S$. Conversely, one can enumerate tuples in $K$ and test polynomial equalities exactly, so a Diophantine subset is recursively enumerable. For an integral basis, the equations $b=\sum_i a_i\omega_i$, $a_i\in\Z$, define $\cO_K$.
\end{proof}

\subsection{Coefficients, subrings and algebras}\label{ss:consequences}
The coordinate equations below define $\Z$ over any number field $K$ with integer coefficients and have rational witnesses for integer inputs. These witnesses give the reduction for Corollary~\ref{cor:algebras}. With a real embedding, one can clear denominators while keeping integer witnesses, and replace the system by a single quartic.

\begin{proposition}\label{prop:uniform-quartic}
Let $K$ be a number field with a real embedding, and suppose that $\Z$ is Diophantine in $K$. There are $m\ge1$ and a polynomial $F_K\in\Z[X,W_1,\ldots,W_m]$ of total degree at most four such that, for any unital subring $R\subseteq K$ and any $x\in R$,
\[
x\in\Z\quad\Longleftrightarrow\quad
F_K(x,\mathbf w)=0\text{ for some }\mathbf w\in R^m.
\]
For $x\in\Z$, the witnesses can be taken in $\Z^m$.
\end{proposition}
\begin{proof}
Introduce intermediate variables to obtain a quadratic system $f_i(X,\mathbf Y)=0$ over $K$ defining $\Z$. Fix a $\Q$-basis $\omega_1=1,\omega_2,\ldots,\omega_d$ of $K$ and substitute $Y_j=\sum_r\omega_r U_{jr}$. Expansion in this basis and a fixed common denominator $c\in\Z_{>0}$ give the polynomial identities
\[
c f_i\bigl(X,(\textstyle\sum_r\omega_r U_{jr})_j\bigr)
=\sum_{r=1}^d\omega_r g_{ir}(X,\mathbf U),
\qquad g_{ir}\in\Z[X,\mathbf U],\quad\deg g_{ir}\le2.
\]
For $x\in\Z$, the original witnesses have rational basis coordinates, which satisfy all the $g_{ir}$. Conversely, any solution of these coordinate equations in $K$ determines a solution of the original system by the displayed identities, and hence $x\in\Z$. This direction does not use any linear independence of the $\omega_r$.

Homogenize each $g_{ir}$ to degree two in all its variables, and add the equations
\[
g_{ir}^{\mathrm{hom}}(A_0,\mathbf A,q)=0,\qquad
A_0=qX,\qquad q=1+t_1^2+\cdots+t_4^2.
\]
The sum of the squares of these quadratic equations is $F_K$. Fix one real embedding $\tau:K\hookrightarrow\mathbb R$. Applying $\tau$ at a zero of $F_K$ shows that each squared expression is zero. Moreover, $\tau(q)=1+\sum_i\tau(t_i)^2\ge1$, so $q\ne0$. Division by $q$ gives a solution of the coordinate system in $K$, so $X\in\Z$.

Conversely, for an integer $X$, take rational coordinate witnesses and choose a common positive integer denominator $q$. Then $A_0=qX$ and $\mathbf A=q\mathbf U$ are integral, and Lagrange's four-square theorem gives integers $t_i$ with $q-1=\sum_i t_i^2$. All witnesses are integers and hence belong to any such $R$. The polynomial is independent of $R$ and has degree at most four.
\end{proof}

\begin{proof}[Proof of Corollary~\ref{cor:main}(2) and (3)]
Suppose that $K$ has a real embedding. Theorem~\ref{thm:main} and Proposition~\ref{prop:uniform-quartic} prove (2). For (3), fix a computable encoding of polynomials with integer coefficients, and let $S\subset\Z$ be the set of codes of equations having an integer solution. This set is recursively enumerable and undecidable. Choose a DPRM polynomial $P(t,\mathbf u)$ defining $S$. For each integer input $t$, impose on every entry of $\mathbf u$ the quadratic system whose sum of squares is $F_K$, and add the equation $P(t,\mathbf u)=0$. Keeping $t$ as a variable, express this last equation by additions and multiplications, with quadratic equations for the intermediate variables. The resulting system has a fixed number of variables and equations, all of degree at most two. Its sum of squares is a single quartic $U_K(T,\mathbf W)$ with integer coefficients. The specializations $U_K(t,\mathbf W)$ involve at most a fixed number $N_K$ of variables and are computable from $t$. Over any $R\subseteq K$ containing $1$, applying a real embedding shows that every quadratic equation vanishes, so $\mathbf u\in\Z$ and $t\in S$. Conversely, for $t\in S$ there are integer values of $\mathbf u$, of the witnesses for the defining systems, and of every intermediate variable. Thus the same reduction from integer solvability works for every such $R$.
\end{proof}

\begin{proof}[Proof of Corollary~\ref{cor:algebras}]
Choose a maximal ideal $\mathfrak m$ of $A$. By Zariski's lemma, $L=A/\mathfrak m$ is a number field. Theorem~\ref{thm:main} and the coordinate expansion at the start of the proof of Proposition~\ref{prop:uniform-quartic} give polynomials
\[
\Phi_j(X,\mathbf U)\in\Z[X,\mathbf U]\qquad(1\le j\le s)
\]
such that every integer $n$ has witnesses $\mathbf U\in\Q^N$ with $\Phi_j(n,\mathbf U)=0$ for all $j$, while any solution over $L$ has $X\in\Z$.

Given $P\in\Z[X_1,\ldots,X_r]$, form the system
\[
P(\mathbf X)=0,\qquad
\Phi_j(X_i,\mathbf U_i)=0\quad(1\le i\le r,\ 1\le j\le s).
\]
An integer zero of $P$ supplies rational witnesses, hence a solution in $A$. Conversely, a solution in $A$ maps to a solution in $L$, where the images of all $X_i$ are integers and give an integer zero of $P$.

Write the equations of this system as $F_1=\cdots=F_m=0$. Choose a prime $\ell>\max\{m,[L:\Q]\}$ and put $F_\ell=\Q(\theta)$ with $\theta^\ell=2$. The fields $F_\ell$ and $L$ have coprime degrees and are linearly disjoint, so $F_\ell\otimes_\Q L$ is a field. The norm polynomial
\[
\Psi=\Nm_{F_\ell/\Q}\!\left(\sum_{j=1}^m\theta^{j-1}F_j\right)
\]
has integer coefficients and is effectively computable from $P$. If $\Psi$ vanishes over $A$, reduction modulo $\mathfrak m$ gives zero norm from the field $F_\ell\otimes_\Q L$ to $L$. Thus $\sum_j\theta^{j-1}F_j=0$ after reduction. Linear independence over $L$ gives $F_j=0$ there for every $j$, and hence an integer zero of $P$. Conversely, the rational witnesses supplied by an integer zero of $P$ make $\Psi$ vanish in $A$. Thus $P$ has an integer zero if and only if $\Psi$ has a zero in $A$, proving the corollary.
\end{proof}

\begin{remark}\label{rem:uniform}
The defining equations cannot be chosen independently of $K$. Indeed, a single existential formula with integer coefficients defining $\Z$ in all totally real number fields would define $\Z$ in the field $\Q^{\mathrm{tr}}$ of all totally real algebraic numbers: any element and finite tuple of witnesses lie in one totally real number field. This would contradict the decidability of the elementary theory of $\Q^{\mathrm{tr}}$~\cite[Thm.~10.1]{FHV}.
\end{remark}

\section{The general number field case}\label{sec:consequences}
For a number field $K$, we deduce the logarithmic height bound of Lemma~\ref{lem:abc-height} from the $abc$ conjecture over $K$. Theorem~\ref{thm:criterion} then gives Corollary~\ref{cor:abc}, and either of the independent proofs~\cite{AACabc,OAIabc} completes the proof of Theorem~\ref{thm:main}.

Write $abc_K$ for the assertion that, for every $\varepsilon>0$,
\[
h(a:b:c)\le(1+\varepsilon)\operatorname{rad}_K(a:b:c)+O_{K,\varepsilon}(1)
\qquad(a,b,c\in K^\times,\ a+b=c),
\]
where
\[
\operatorname{rad}_K(a:b:c)
=\frac1{[K:\Q]}\sum_{\substack{v\text{ finite}\\v(a),v(b),v(c)\text{ not all equal}}}\log\Nm v.
\]
Both the height and the radical are normalized by $[K:\Q]$, as are the counting functions in~\cite[\S2]{PV}.

\begin{lemma}\label{lem:abc-height}
Assume $abc_K$, and let $\Theta$ consist of $m\ge5$ distinct rational marks, including zero. With $D_\Theta$ as in Definition~\ref{def:contact}, we have
\[
h(T)\ll1+\log D_\Theta(T)\qquad(T\in K\setminus\Theta).
\]
\end{lemma}
\begin{proof}
Put $d=[K:\Q]$. Write $N^{(1)}(T)$ for the sum of $d^{-1}\log\Nm v$ over the finite places outside a fixed exceptional set where $T$ meets one of the marks, counting each place once. Enlarging this exceptional set changes the truncated count by a bounded amount. The truncated height inequality on $\mathbb P^1$, which follows from $abc_K$ by Belyi's construction, gives
\[
(m-2-\varepsilon/2)h(T)\le N^{(1)}(T)+O_\varepsilon(1);
\]
see~\cite[\S2, Conj.~2.1 and Lemma~2.2]{PV} for the truncated formulation and the odd-valuation argument and~\cite{ElkiesABC,Granville} for the Belyi reduction. The Belyi map may be taken over $\Q$, so $abc_K$ suffices for $T\in K$. At a contact of positive even order, twice the truncated contribution is at most the contribution counted with multiplicity; at a contact of positive odd order, it is at most that contribution plus $d^{-1}\log\Nm v$. Summing the height inequalities for the $m$ linear factors, we obtain
\[
2N^{(1)}(T)\le m h(T)+d^{-1}\log D_\Theta(T)+O(1).
\]
The two inequalities imply
\[
(m-4-\varepsilon)h(T)\le d^{-1}\log D_\Theta(T)+O_\varepsilon(1).
\]
Taking $0<\varepsilon<m-4$ proves the assertion.
\end{proof}

\begin{remark*}
The coefficient $m-4$ is minus twice the orbifold Euler characteristic $2-m/2$ of $\mathbb P^1$ with order two at each mark, so the condition $m\ge5$ says that this Euler characteristic is negative, as for the covering constructed in \S\ref{sec:height}. The modular argument gives a polynomial height bound for its five marks, while $abc_K$ gives a logarithmic bound.
\end{remark*}

\begin{proof}[Proof of Corollary~\ref{cor:abc}]
Take $\Theta=\{0,1,2,3,4,5\}$ and $H=K$, with no prescribed poles. By Lemma~\ref{lem:abc-height}, the height hypothesis~\eqref{eq:height} holds with $\kappa=1/(4[K:\Q])$, so Theorem~\ref{thm:criterion} applies. If $K$ has a real embedding, Proposition~\ref{prop:uniform-quartic} gives a uniform quartic definition over its unital subrings.
\end{proof}

\begin{proof}[Completion of the proof of Theorem~\ref{thm:main}]
The independent proofs~\cite{AACabc,OAIabc} give $abc_K$ for every $K$.\footnote{In the formulation of~\cite[Thm.~B]{OAIabc}, apply the theorem to the binary form $XY(X+Y)$ with its parameter $\eta=\varepsilon/(1+\varepsilon)$. Since $h(a:b:a+b)=h(a:b)+O(1)$, this gives $abc_K$ in the normalization above.} Corollary~\ref{cor:abc} completes the proof.
\end{proof}

\appendix
\section{Auxiliary proofs}\label{sec:auxiliary}
We prove Lemma~\ref{lem:rankone} on the rank-one module, Lemma~\ref{lem:odd} on simultaneous conditions at odd valuations, and Lemma~\ref{lem:scalar} on scalar correction.

\subsection{Construction of the rank-one module}\label{app:rank}
Twisting at triples of primes reduces the Selmer group to the subspace coming from torsion. On a final twist, an explicit point accounts for an increase of one in the Selmer dimension, giving free $\cO$-rank one.

For $r\in\cO_M\setminus\{0\}$ put $\lambda=1-\zeta_3$ and $V_r=\Sel_\lambda(E_r/M)$. The Kummer map
\[
\operatorname{kum}_r:E_r(M)/\lambda E_r(M)\longrightarrow M^\times/M^{\times3}
\]
is given by $(x,y)\mapsto[y+r]$ away from $y=-r$, and sends $(0,r)$ to $[2r]$; see~\cite[Thm.~2.3]{Schaefer}, applied to the function $y+r$, whose divisor is $3(0,-r)-3(0_E)$. The map has its usual extension at the omitted torsion point and the identity.

\begin{samepage}
\begin{lemma}\label{lem:kummer-images}
At a finite place $v\nmid6r$, the local Kummer image is the unramified line in $M_v^\times/M_v^{\times3}$. If $v\nmid6$ and $v(r)=1$, it is the ramified line generated by $[2r]$. At every finite place, the local Kummer image is its own annihilator under the cubic Hilbert pairing.
\end{lemma}
\end{samepage}
\begin{proof}
At a place $v\nmid6$ with $v(r)=1$, the equation has split reduction of type IV: the non-singular component is additive, the component group has order three, and $(0,r)$ has non-trivial component. Multiplication by $\lambda$ is an automorphism on the identity component and on the deep formal group, since $v\nmid3$. Hence the local quotient has order three, and $[2r]$, whose valuation is one, generates its image. At good places the analogous calculation identifies the image with the unramified line.

For self-duality, note that the dual isogeny is $\bar\lambda=-\zeta_3^2\lambda$, so its Kummer image agrees with that of $\lambda$, up to an automorphism of the kernel. Local Tate duality identifies these two images as exact annihilators~\cite[Lemma~2.4]{Fisher}. Fix the identification with $\mu_3$ determined by $(0,r)$ and $\zeta_3$, compatibly with the Kummer formula\footnote{Changing this convention only multiplies the pairing by a fixed non-zero element of $\F_3$.} for every $r$. The twists below are local cubes above two and three, so the local images there remain unchanged.
\end{proof}

\begin{lemma}\label{lem:selmer-change}
Suppose a cubic twist changes the local conditions only at three good primes $\mathfrak q_1,\mathfrak q_2,\mathfrak q_3$, replacing the unramified lines by ramified lines. If $e$ is the rank of the old residue map $V_r\to\F_3^3$, then
\[
\dim_{\F_3}V_{\mathrm{new}}\le\dim_{\F_3}V_r+3-2e.
\]
\end{lemma}
\begin{proof}
Put $s=\dim_{\F_3}V_r$ and write the old residue map as
\[
V_r\longrightarrow\F_3^3,\qquad
x\longmapsto\bigl(\operatorname{res}_{\mathfrak q_i}(x)\bigr)_{i=1}^3.
\]
The entries are the cubic residue symbols, written additively in $\F_3$ with respect to the fixed $\zeta_3$.
Map a new Selmer class to its three valuations modulo three. A class in the kernel has trivial localization at each new prime, because the new ramified line meets the old unramified line only in zero; the kernel consists of the old classes vanishing at all three primes, and has dimension $s-e$. For an old class $x$ and a new class $y$, the Hilbert symbol is trivial away from the three primes by the local self-duality of Lemma~\ref{lem:kummer-images}. At a new prime its exponent is the old cubic residue symbol times the new valuation, with the fixed convention above. Global reciprocity gives
\[
\sum_{i=1}^3\operatorname{res}_{\mathfrak q_i}(x)\,
v_{\mathfrak q_i}(y)=0\quad\text{in }\F_3.
\]
Thus the valuation image has dimension at most $3-e$, and
\begin{equation}\label{eq:selmerdrop}
\dim V_{\mathrm{new}}\le(s-e)+(3-e).\qedhere
\end{equation}
\end{proof}

\begin{proof}[Proof of Lemma~\ref{lem:rankone}]
By weak approximation, choose an integral $r$ of valuation one at $w_*$ and zero at $\sigma^{-1}w_*$. We preserve these valuations modulo three. The class $[2r]$ is non-zero by its valuation at $w_*$. Write $s=\dim_{\F_3}V_r$.

\emph{Reducing the Selmer group.} We reduce $V_r$ to $\langle[2r]\rangle$. If $s\ge2$, choose independent $g_1,g_2\in V_r^\vee$ and put $g_3=-g_1-g_2$. By Kummer theory these are automorphisms of $M(\sqrt[3]{V_r})/M$, an abelian extension unramified outside $6r$. Choose a ray modulus supported on the places above $6rp_*$, sufficiently deep that its ray class field contains this extension and that elements congruent to one are local cubes at its support. Lift $g_1,g_2$ to ray classes and take the negative of their sum as the third class; it restricts to $g_3$. Choose distinct primes in these three classes, avoiding the modulus. Their product has a generator $t$ congruent to one modulo the modulus. Replacing $r$ by $rt$ changes only the three selected lines and preserves the prescribed valuations. The residue map has rank $e=2$, so~\eqref{eq:selmerdrop} lowers the dimension by at least one. Since $[2r]$ remains non-zero, iteration ends at $s=1$.

\emph{The final twist.} Choose a positive integer $C$ supported on, and divisible by, every prime below $6rp_*$. Take its valuation at each such prime so large that $1\pmod C$ is a local cube at every place of $M$ above its support. Replace $r$ by $C^3r$; the change $(x,y)\mapsto(C^2x,C^3y)$ is an isomorphism $E_r\to E_{C^3r}$ and preserves the Selmer dimension and the prescribed valuations modulo three. Choose a unit $u\pmod{C\cO_M}$ which is one at every prime-power factor except the one at $w_*$, and whose residue there generates $\F_{p_*}^\times$. Since $M$ contains $\zeta_3$, it is totally complex. The prime-triple theorem~\cite[Prop.~3.1]{ABHS}, applied with $F=M$, $I=\cO_M$, $\beta=2r$ and residues $(u,u^4,u)$, gives prime elements
\[
\pi_3=\pi_1+2r\pi_2,\qquad
(\pi_1,\pi_2,\pi_3)\equiv(u,u^4,u)\pmod{C\cO_M}.
\]
The residue classes are compatible with the equation because $C\mid r$. The elements are units at every prime dividing $2r$. If $\gamma$ is the residue of $u$ at $w_*$, their absolute norms satisfy
\[
\Nm_{M/\Q}(\pi_1)\equiv\gamma,\qquad
\Nm_{M/\Q}(\pi_2)\equiv\gamma^4\pmod{p_*}.
\]
These residues differ. A unit of the totally complex field $M$ has norm $+1$, so the first two prime ideals are distinct. If the third prime ideal equalled either of the first two, the linear relation and coprimality with $2r$ would imply that the first two ideals coincide. Thus all three are distinct.

For each $i$, the cubic Hilbert symbol $(2r,\pi_i)$ is non-trivial at $w_*$: $w_*(2r)\equiv1\pmod3$ and all three prescribed residues are non-cubes there. It is trivial at the other primes dividing $6rp_*$, where $\pi_i$ is a local cube, and at all remaining primes except $(\pi_i)$, where both arguments are units. By reciprocity, $[2r]$ has non-zero cubic residue at $(\pi_i)$.

\emph{Conclusion.} Set $a=r\pi_1\pi_2\pi_3$. The product is $u^6\pmod C$, hence a local cube at every place above $6rp_*$. Only the three new lines change. The old Selmer dimension and the residue-map rank are both one, so $\dim V_a\le2$ by Lemma~\ref{lem:selmer-change}. By the prime relation,
\[
Q=\bigl(\pi_1\pi_3,\,\pi_1\pi_3(\pi_1+r\pi_2)\bigr)\in E_a(M),
\qquad y(Q)+a=\pi_1\pi_3^2.
\]
Indeed $y(Q)^2-x(Q)^3=r^2\pi_1^2\pi_2^2\pi_3^2=a^2$. The Kummer classes of $(0,a)$ and $Q$ have valuation vectors $(1,1,1)$ and $(1,0,2)$ at the three new primes. They are independent; together with $\dim V_a\le2$, this gives $\dim E_a(M)/\lambda E_a(M)=2$. Its torsion quotient has dimension one: for the finite torsion module the kernel and cokernel of $\lambda$ have the same size, and $E_a[\lambda](M)$ has order three. It follows that the free $\cO$-rank is one.
\end{proof}

\subsection{Testing at odd valuations}\label{app:odd}
We extend a predicate containing $\Z$ to one containing all algebraic integers by applying it to the coefficients of a norm polynomial.

\begin{lemma}\label{lem:no-odd-poles}
For any number field $F$, there is a Diophantine subset $\mathcal D\subset F$ containing $\cO_F$ such that no element of $\mathcal D$ has negative odd valuation at any finite place.
\end{lemma}
\begin{proof}
By~\cite[Thm.~A]{BBph}, there is a Diophantine subset $\Phi\subset F$ containing $\Z$ such that no element of $\Phi$ has negative odd valuation at any finite place.

Choose an integral basis $\omega_1,\ldots,\omega_n$ of $F/\Q$, put $a(Y)=\sum_j\omega_jY_j$, and form the integer polynomial
\[
G(Y,T)=\Nm_{F/\Q}\bigl(1+a(Y)a(T)\bigr)\in\Z[Y,T].
\]
The norm is taken before specialization. Require $u=a(y)$ for some $y\in F^n$ with all coefficients of $G(y,T)$ in $\Phi$. If $u$ is integral, its integer coordinates $y$ meet this requirement, since $\Phi$ contains $\Z$.

At a rational prime unramified in $F$, its normal closure is unramified too, and the matrix $(\sigma(\omega_j))_{\sigma,j}$ is integral with unit determinant. Thus $S_\sigma=\sum_j\sigma(\omega_j)T_j$ is an invertible integral change of variables there. In these variables
\[
G(y,T)=\prod_\sigma(1+u_\sigma S_\sigma),\qquad
u_\sigma=\sum_j\sigma(\omega_j)y_j.
\]
Here the $y_j$ are not conjugated, so the $u_\sigma$ need not be conjugates of $u$; but $u_1=u$ for the identity embedding. In each homogeneous degree the substitution induces an invertible integral matrix on the monomial basis, so it preserves the ideal generated by the coefficients. Consequently, after ordering the valuations of the $u_\sigma$, the least coefficient valuation in degree $m$ is the sum of the $m$ smallest valuations. If the first negative odd valuation occurs in position $m$, this sum is negative and odd, since the preceding negative valuations are even. Some coefficient attains this minimum, contradicting its membership in $\Phi$. Since these primes are unramified in the normal closure, passing to it does not change the parity of valuations. At the finitely many places over primes ramified in $F$, require $u$ to belong to the fixed valuation rings, which are Diophantine~\cite[\S3, pp.~203--204]{Rumely}. The resulting set $\mathcal D$ contains $\cO_F$ and excludes negative odd valuations at every finite place.
\end{proof}

\begin{proof}[Proof of Lemma~\ref{lem:odd}]
Work over $k$, and choose $\mathcal D\subset k$ as in Lemma~\ref{lem:no-odd-poles}. Fix integral ideals $J_1,\ldots,J_t$ representing $\Cl(k)$. Choose a positive integer $c$ whose prime divisors include those below every $J_a$, with
\[
v(c)>\max_a v(J_a)\qquad(v\mid c),
\]
and write $S_c$ for the finite set of places dividing $c$.

For an array with $q$ rows, introduce a squareclass representative $g'\in gk^{\times2}$ and coefficients $e_0,\ldots,e_q\in k$ with $\sum_{i=0}^q e_i=1$. Require
\[
g',\qquad \frac{c^2e_0^2}{g'},\qquad
\frac{c^2(e_it_{ij})^2}{g'}\quad(i\ge1,\ \text{all }j)
\]
to belong to $\mathcal D$.

Suppose these conditions hold. At a place $v\notin S_c$ with $v(g)$ odd, $v(g')$ is odd and positive because $g'\in\mathcal D$. Every non-zero displayed ratio also has odd valuation, which is positive by membership in $\mathcal D$. This gives
\[
v(e_0)\ge\frac{v(g')+1}{2},\qquad
v(e_it_{ij})\ge\frac{v(g')+1}{2}.
\]
Since $\sum_{i\ge1}e_i=1-e_0$ is a unit, some $e_i$ with $i\ge1$ has valuation at most zero; all entries of its row then have positive valuation.

Conversely, suppose some row vanishes modulo $v$ at every $v\notin S_c$ where $v(g)$ is odd. Write $(g)=IJ^2$ with $I$ integral squarefree and $J$ fractional. Choose $J_a$ in the class of $J$. Scaling $g$ by a square gives a representative $g'$ with $(g')=IJ_a^2$. It is integral, its valuations outside $S_c$ are zero or one, and
\[
v(g')\le1+2\max_a v(J_a)<2v(c)\qquad(v\in S_c).
\]
At each place outside $S_c$ with $v(g')=1$, choose integral $e_i$ close to the coordinate vector selecting a row that vanishes modulo that place, and sufficiently close to zero in the other coordinates to clear the poles of those rows. At all remaining poles of array entries and at the places of $S_c$, take every $e_i$, $i\ge1$, sufficiently close to zero. By the Chinese remainder theorem, these choices can be made simultaneously. Put $e_0=1-\sum_{i\ge1}e_i$. All the displayed arguments are integral, including the first ratio at $S_c$ by the last inequality, and so belong to $\mathcal D$. This proves the lemma.
\end{proof}

\subsection{Scalar correction}\label{ss:scalar-correction}
The conductor bound requires a splitting field of bounded degree and scalar corrections whose squares are characters unramified outside a fixed set. The scalar correction over an arbitrary number field follows from Tate's vanishing theorem; compare~\cite[Thm.~1.9]{Sun}.

\begin{lemma}\label{lem:scalar}
Fix a number field $K$, a finite set $S_0$ containing the dyadic places and prime ideals generating $\Cl(K)$, and an integer $N$. Let $L_0/K$ be Galois of degree at most $N$, unramified outside $S_0\cup\Sigma$, where $\Sigma$ is a varying finite set of odd places. Let $\epsilon$ be a normalized sign cocycle on $\Gal(L_0/K)$ whose inflated Brauer class is supported on $S_0$ and the real places. There are a finite set $S_1\supset S_0$ and a finite list of finite-order characters, depending only on $K,S_0$, and a cochain $\beta:G_K\to\overline\Q^\times$ such that $\delta\beta=\epsilon$ and $\beta^2$ is on this list. The fixed field $L'$ of $\ker(\beta|_{G_{L_0}})$ in $\overline K$ is Galois over $K$, of degree bounded in terms of $K,S_0,N$, and unramified outside $S_1\cup\Sigma$.
\end{lemma}
\begin{proof}
Albert--Brauer--Hasse--Noether gives only finitely many two-torsion Brauer classes supported on the fixed set. The exact sequence of trivial $G_K$-modules
\[
0\longrightarrow\tfrac12\Z/\Z\longrightarrow\Q/\Z
\xrightarrow{\,2\,}\Q/\Z\longrightarrow0
\]
where $\tfrac12\Z/\Z$ is identified with the sign group, and Tate's vanishing $H^2(G_K,\Q/\Z)=0$ (see Patrikis~\cite[Thm.~2.1.1]{Patrikis}) show that every such class is the boundary of a finite-order character $\chi$. Choose one $\chi$ for each class. Taking pointwise square roots of $\chi$ and correcting by a sign cochain gives $\beta^2=\chi$ and $\delta\beta=\epsilon$. The values of $\beta$ lie in a fixed finite group of roots of unity, so their orders are uniformly bounded.

On $G_{L_0}$ the cochain $\beta$ is a character. It is conjugation-invariant: in the coboundary formula the cocycle is inflated and normalized, so terms with an argument in $G_{L_0}$ equal one. Enlarge $S_0$ to a fixed $S_1$ containing the conductors of the finitely many $\chi$. At any place outside $S_1\cup\Sigma$, inertia lies in $G_{L_0}$ and $\beta$ restricts to a quadratic or trivial character. Only finitely many such restrictions are non-trivial, since $\beta$ is continuous with finite image.

Let $I$ be the product of the primes where these inertia characters are non-trivial. Choose a fractional ideal $J$ supported on the fixed class group generators with $IJ=(a)$. The character of $K(\sqrt a)/K$ has the unique non-trivial quadratic inertia character at every prime dividing $I$ and is unramified at all other odd places outside $S_1$. Twisting $\beta$ by this character cancels the non-trivial inertia restrictions at these primes and preserves both $\beta^2$ and $\delta\beta$. The conjugation-invariant character $\beta|_{G_{L_0}}$ now cuts out a field $L'$ Galois over $K$, with
\[
[L':K]\le [L_0:K]\,\#\im(\beta|_{G_{L_0}}),
\]
a uniform bound. Its ramification has the asserted support.
\end{proof}

\renewcommand{\bibliofont}{\footnotesize\linespread{0.93}\selectfont}


\begin{thebibliography}{BB26-Th}

\bibitem[AAC26]{AACabc}L.~Alp\"oge and an anonymous collaborator, with the assistance of Claude, Lean proofs of the $abc$ conjecture over number fields (2026), readable edition and verification by A.~V.~Sutherland, \url{https://math.mit.edu/~drew/alpoge-anon-claude/}; see \texttt{AbcInequalityFields}.

\bibitem[ABHS26]{ABHS}L.~Alp\"oge, M.~Bhargava, W.~Ho and A.~Shnidman, \emph{Rank stability in quadratic extensions and Hilbert's tenth problem for the ring of integers of a number field}, Invent. Math. \textbf{243} (2026), 1129--1139, \url{https://doi.org/10.1007/s00222-025-01392-3}.

\bibitem[Alp21]{Alp21}L.~Alp\"oge, \emph{Modularity and effective Mordell I}, \href{https://arxiv.org/abs/2109.07917v2}{arXiv:2109.07917v2} (2021).

\bibitem[AC89]{AC}J.~Arthur and L.~Clozel, \emph{Simple algebras, base change, and the advanced theory of the trace formula}, Annals of Mathematics Studies \textbf{120}, Princeton University Press, Princeton, NJ, 1989.

\bibitem[BG08]{BG}S.~Baba and H.~Granath, \emph{Genus 2 curves with quaternionic multiplication}, Canad. J. Math. \textbf{60} (2008), 734--757.

\bibitem[Bel80]{Belyi}G.~V.~Belyi, \emph{On Galois extensions of a maximal cyclotomic field}, Math. USSR-Izv. \textbf{14} (1980), 247--256.

\bibitem[BB26]{BB}M.~Bhargava and A.~Burungale, \emph{A Diophantine definition of $\Z$ in $\Q$}, \href{https://arxiv.org/abs/2611.16130v2}{arXiv:2611.16130v2}.

\bibitem[BB26-Th]{BBph}M.~Bhargava and A.~Burungale, \emph{Hilbert's tenth problem, Pheidas predicates and congruent number elliptic curves}, \href{https://drive.google.com/file/d/19yBSHv6SsD0NaL1RWM8sgs86rKOzgvKr/view?usp=sharing}{preprint}, November 2026.

\bibitem[Cas73]{Casselman}W.~Casselman, \emph{On some results of Atkin and Lehner}, Math. Ann. \textbf{201} (1973), 301--314.

\bibitem[DPR61]{DPR}M.~Davis, H.~Putnam and J.~Robinson, \emph{The decision problem for exponential Diophantine equations}, Ann. of Math. (2) \textbf{74} (1961), 425--436.

\bibitem[Den75]{Den75}J.~Denef, \emph{Hilbert's tenth problem for quadratic rings}, Proc. Amer. Math. Soc. \textbf{48} (1975), 214--220, \url{https://doi.org/10.1090/S0002-9939-1975-0360513-3}.

\bibitem[Den80]{Den80}J.~Denef, \emph{Diophantine sets over algebraic integer rings. II}, Trans. Amer. Math. Soc. \textbf{257} (1980), 227--236.

\bibitem[DL78]{DL78}
J.~Denef and L.~Lipshitz, \emph{Diophantine sets over some rings of algebraic integers}, J. London Math. Soc. (2) \textbf{18} (1978), 385--391.

\bibitem[Elk91]{ElkiesABC}N.~D.~Elkies, \emph{ABC implies Mordell}, Int. Math. Res. Not. (1991), no.~7, 99--109.

\bibitem[Elk98]{Elkies}N.~D. Elkies, \emph{Shimura curve computations}, in \emph{Algorithmic Number Theory}, Lecture Notes in Computer Science \textbf{1423}, Springer, 1998, 1--47.

\bibitem[Fal83]{Faltings}G.~Faltings, \emph{Endlichkeitss\"atze f\"ur abelsche Variet\"aten \"uber Zahlk\"orpern}, Invent. Math. \textbf{73} (1983), 349--366.

\bibitem[Fis03]{Fisher}T.~Fisher, \emph{The Cassels--Tate pairing and the Platonic solids}, J. Number Theory \textbf{98} (2003), 105--155.

\bibitem[FHV94]{FHV}M.~D.~Fried, D.~Haran and H.~V\"olklein, \emph{Real Hilbertianity and the field of totally real numbers}, in: Arithmetic Geometry (Tempe, 1993), Contemp. Math. \textbf{174}, Amer. Math. Soc., 1994, 1--34.

\bibitem[GR14]{GR}\'E.~Gaudron and G.~R\'emond, \emph{Polarisations et isog\'enies}, Duke Math. J. \textbf{163} (2014), 2057--2108.

\bibitem[Gee06]{Gee06}T.~Gee, \emph{A modularity lifting theorem for weight two Hilbert modular forms}, Math. Res. Lett. \textbf{13} (2006), 805--811.

\bibitem[Gee09]{Gee}T.~Gee, \emph{Erratum---A modularity lifting theorem for weight two Hilbert modular forms}, Math. Res. Lett. \textbf{16} (2009), 57--58.

\bibitem[Gra98]{Granville}A.~Granville, \emph{ABC allows us to count squarefrees}, Int. Math. Res. Not. (1998), no.~19, 991--1009.

\bibitem[SGA7]{SGA7}A.~Grothendieck, \emph{Mod\`eles de N\'eron et monodromie}, in: Groupes de monodromie en g\'eom\'etrie alg\'ebrique (SGA~7~I), Lecture Notes in Math. \textbf{288}, Springer, 1972, Exp.~IX, 313--523.

\bibitem[JL70]{JL}H.~Jacquet and R.~P.~Langlands, \emph{Automorphic Forms on $\mathrm{GL}(2)$}, Lecture Notes in Math. \textbf{114}, Springer, 1970.

\bibitem[Jas26]{Jaswal}M.~Jaswal, \emph{Diophantine definitions of $\Z$ in totally real fields from rank-one elliptic curves}, preprint (2026), \url{https://hexagonmath.org/2611.01058v2}.

\bibitem[Jav14]{Jav}A.~Javanpeykar, \emph{Polynomial bounds for Arakelov invariants of Belyi curves}, Algebra Number Theory \textbf{8} (2014), 89--140.

\bibitem[KMM+20]{Kai}W.~Kai, M.~Mimura, A.~Munemasa, S.~Seki and K.~Yoshino, \emph{Constellations in prime elements of number fields}, \href{https://arxiv.org/abs/2012.15669v2}{arXiv:2012.15669v2}, version of 4 April 2022.

\bibitem[KLN19]{KLN}J.~K\"onig, F.~Legrand and D.~Neftin, \emph{On the local behavior of specializations of function field extensions}, Int. Math. Res. Not. (2019), 2951--2980, \url{https://doi.org/10.1093/imrn/rny016}.

\bibitem[Koe16]{Koe16}
J.~Koenigsmann, \emph{Defining $\Z$ in $\Q$}, Ann. of Math. (2) \textbf{183} (2016), 73--93.

\bibitem[KP27]{KP}P.~Koymans and C.~Pagano, \emph{Hilbert's tenth problem via additive combinatorics}, J. Amer. Math. Soc. \textbf{40} (2027), 195--234, \url{https://doi.org/10.1090/jams/1081}.

\bibitem[Mat70]{Mat}Yu.~V. Matiyasevich, \emph{Enumerable sets are Diophantine}, Soviet Math. Dokl. \textbf{11} (1970), 354--358.

\bibitem[Mil05]{Milne}J.~S. Milne, \emph{Introduction to Shimura varieties}, in \emph{Harmonic Analysis, the Trace Formula, and Shimura Varieties}, Clay Math. Proc. \textbf{4}, Amer. Math. Soc., Providence, RI, 2005, 265--378; revised notes (2017), \url{https://www.jmilne.org/math/xnotes/svi.pdf}.

\bibitem[Mol17]{Molina}S.~Molina, \emph{Galois action on $\overline{\Q}$-isogeny classes of abelian $L$-surfaces with quaternionic multiplication}, Acta Arith. \textbf{181} (2017), 369--392, \url{https://doi.org/10.4064/aa170504-20-9}; \href{https://arxiv.org/abs/1304.6207v2}{arXiv:1304.6207v2}.

\bibitem[OAI]{OAI}OpenAI, \emph{Hilbert's tenth problem over the rational numbers}, \href{https://github.com/openai/math/blob/main/preprints/Hilberts-tenth-problem-over-the-rational-numbers-October-6-2026/main.pdf}{manuscript}, 6 October 2026.

\bibitem[OAI26]{OAIabc}OpenAI, \emph{The $abc$ conjecture}, \href{https://github.com/openai/math/blob/main/preprints/The-abc-conjecture-December-11-2026/paper.pdf}{manuscript}, 11 December 2026.

\bibitem[PV26]{PV}H.~Pasten and X.~Vidaux, \emph{On Hilbert's tenth problem for number fields}, \href{https://arxiv.org/abs/2611.24748v1}{arXiv:2611.24748v1}.

\bibitem[Pat19]{Patrikis}S.~Patrikis, \emph{Variations on a theorem of Tate}, Mem. Amer. Math. Soc. \textbf{258} (2019), no.~1238.

\bibitem[Paz12]{Pazuki}F.~Pazuki, \emph{Theta height and Faltings height}, Bull. Soc. Math. France \textbf{140} (2012), 19--49.

\bibitem[Phe88]{Phe88}T.~Pheidas, \emph{Hilbert's tenth problem for a class of rings of algebraic integers}, Proc. Amer. Math. Soc. \textbf{104} (1988), 611--620.

\bibitem[Phe00]{Phe00}T.~Pheidas, \emph{An effort to prove that the existential theory of $\Q$ is undecidable}, in \emph{Hilbert's tenth problem: relations with arithmetic and algebraic geometry} (Ghent, 1999), Contemp. Math. \textbf{270}, Amer. Math. Soc., Providence, RI, 2000, 237--252.

\bibitem[Poo02]{Poo02}
B.~Poonen, \emph{Using elliptic curves of rank one towards the undecidability of Hilbert's tenth problem over rings of algebraic integers}, in: Algorithmic Number Theory (ANTS-V), Lecture Notes in Comput. Sci. \textbf{2369}, Springer, Berlin, 2002, 33--42.

\bibitem[Poo03]{Poo03}
B.~Poonen, \emph{Hilbert's tenth problem and Mazur's conjecture for large subrings of $\Q$}, J. Amer. Math. Soc. \textbf{16} (2003), 981--990.

\bibitem[Poo09]{Poo09}
B.~Poonen, \emph{Characterizing integers among rational numbers with a universal-existential formula}, Amer. J. Math. \textbf{131} (2009), 675--682.

\bibitem[PS05]{PS05}B.~Poonen and A.~Shlapentokh, \emph{Diophantine definability of infinite discrete nonarchimedean sets and Diophantine models over large subrings of number fields}, J. Reine Angew. Math. \textbf{588} (2005), 27--47.

\bibitem[Rem22]{Remond}G.~R\'emond, \emph{Propri\'et\'es de la hauteur de Faltings}, Ann. Sc. Norm. Super. Pisa Cl. Sci. \textbf{23} (2022), 1589--1596.

\bibitem[Rob49]{Rob49}
J.~Robinson, \emph{Definability and decision problems in arithmetic}, J. Symbolic Logic \textbf{14} (1949), 98--114.

\bibitem[Rob59]{Rob59}J.~Robinson, \emph{The undecidability of algebraic rings and fields}, Proc. Amer. Math. Soc. \textbf{10} (1959), 950--957.

\bibitem[Rum80]{Rumely}R.~Rumely, \emph{Undecidability and definability for the theory of global fields}, Trans. Amer. Math. Soc. \textbf{262} (1980), 195--217.

\bibitem[Rya26]{Ryan}J.~Ryan, \emph{Diophantine definition of the integers in every fixed totally real number field}, preprint (2026), \url{https://hexagonmath.org/2612.00096v1}.

\bibitem[Sai09]{Saito}T.~Saito, \emph{Hilbert modular forms and $p$-adic Hodge theory}, Compos. Math. \textbf{145} (2009), 1081--1113.

\bibitem[Sch98]{Schaefer}E.~F. Schaefer, \emph{Computing a Selmer group of a Jacobian using functions on the curve}, Math. Ann. \textbf{310} (1998), 447--471.

\bibitem[ST68]{ST}J.-P.~Serre and J.~Tate, \emph{Good reduction of abelian varieties}, Ann. of Math. (2) \textbf{88} (1968), 492--517.

\bibitem[Shl89]{Shl89}A.~Shlapentokh, \emph{Extension of Hilbert's tenth problem to some algebraic number fields}, Comm. Pure Appl. Math. \textbf{42} (1989), 939--962.

\bibitem[Shl07]{ShlBook}A.~Shlapentokh, \emph{Hilbert's Tenth Problem: Diophantine Classes and Extensions to Global Fields}, New Math. Monogr. \textbf{7}, Cambridge Univ. Press, Cambridge, 2007.

\bibitem[Sie21]{Siegel}C.~L. Siegel, \emph{Darstellung total positiver Zahlen durch Quadrate}, Math. Z. \textbf{11} (1921), 246--275.

\bibitem[Ski09]{Skinner}C.~Skinner, \emph{A note on the $p$-adic Galois representations attached to Hilbert modular forms}, Doc. Math. \textbf{14} (2009), 241--258.

\bibitem[Sun26]{Sun}Z.-W.~Sun, \emph{On Hilbert's tenth problem over quadratic fields}, \href{https://arxiv.org/abs/2611.25002v2}{arXiv:2611.25002v2}.

\bibitem[Voi21]{Voight}J.~Voight, \emph{Quaternion Algebras}, Grad. Texts in Math. \textbf{288}, Springer, Cham, 2021, \url{https://doi.org/10.1007/978-3-030-56694-4}.

\bibitem[vK21]{vK21}R.~von K\"anel, \emph{The effective Shafarevich conjecture for abelian varieties of $\mathrm{GL}_2$-type}, Forum Math. Sigma \textbf{9} (2021), e39, 29~pp., \url{https://doi.org/10.1017/fms.2021.29}.

\bibitem[vKK23]{vKK23}R.~von K\"anel and A.~Kret, \emph{Integral points on coarse Hilbert moduli schemes}, \href{https://arxiv.org/abs/2307.06944v1}{arXiv:2307.06944v1} (2023).

\end{thebibliography}
\end{document}